\documentclass[11pt,a4paper]{article}
\usepackage[margin=28mm]{geometry}
\usepackage{amsmath,amssymb,amsthm}
\IfFileExists{lmodern.sty}{%
  \usepackage[T1]{fontenc}
  \usepackage{lmodern}
}{}
\IfFileExists{mathrsfs.sty}{\usepackage{mathrsfs}}{\let\mathscr\mathcal}
\IfFileExists{microtype.sty}{\usepackage{microtype}}{}
\IfFileExists{tocloft.sty}{%
  \usepackage[titles]{tocloft}
  \setlength{\cftbeforesecskip}{3pt}
  
}{}
\usepackage[colorlinks=true,linkcolor=blue,citecolor=blue,urlcolor=blue]{hyperref}
\numberwithin{equation}{section}
\newtheorem{theorem}{Theorem}[section]
\newtheorem{proposition}[theorem]{Proposition}
\newtheorem{lemma}[theorem]{Lemma}

\theoremstyle{definition}
\newtheorem{definition}[theorem]{Definition}

\theoremstyle{remark}

\newcommand{\R}{\mathbb R}
\newcommand{\Z}{\mathbb Z}
\newcommand{\eps}{\varepsilon}
\newcommand{\NE}{\operatorname{NE}}
\newcommand{\NUE}{\operatorname{NUE}}

\newcommand{\covol}{\operatorname{covol}}
\newcommand{\sys}{\lambda_1}
\newcommand{\pr}{\mathrm{pr}}
\newcommand{\dist}{\operatorname{dist}}

\newcommand{\SL}{\operatorname{SL}}
\newcommand{\supp}{\operatorname{supp}}
\newcommand{\vol}{\operatorname{vol}}
\newcommand{\inj}{\operatorname{inj}}
\newcommand{\diag}{\operatorname{diag}}

\newcommand{\Sadm}{\mathcal S_{\mathrm{LMW}}}
\title{Nonergodic directions
and~arbitrarily~slow divergence for typical surfaces in $\mathcal H_1(1,1)$}
\author{Yuming Wei}%
\date{}
\begin{document}
\maketitle
\vspace{-1.5em}
\begin{abstract}
For almost every area-one translation surface
$X\in\mathcal H_1(1,1)$, the set of directions in which flat area is
nonergodic has Hausdorff dimension $1/2$, as does the set of directions
in which the straight-line flow fails to be uniquely ergodic.
For each such $X$ and every function $R\colon[0,\infty)\to(0,\infty)$
with $R(s)\to\infty$, we construct a direction whose unit-speed
Teichm\"uller ray leaves every compact subset of the moduli space
$\mathcal M_2$. Its distance from its initial point in the quotient
Teichm\"uller metric is at most $R(s)$ for all sufficiently large $s$.

Both constructions use splittings of $X$ into two slit tori. For the
dimension bound, effective equidistribution of the diagonal horocycle
flow gives a lower bound on branching, and integration in period
coordinates controls the mass lost to cusp and periodic-orbit
obstructions. For slow divergence, horocycle returns of pairs of
slits allow the construction to remain at a fixed determinant scale
until the prescribed distance bound permits a move to a smaller scale.
\end{abstract}

\setcounter{tocdepth}{2}
\begingroup
\small
\setlength{\parskip}{0pt}
\tableofcontents
\endgroup
\clearpage

\section{Introduction}\label{sec:intro}
A translation surface is a pair $(X,\omega)$ consisting of a compact Riemann
surface and a nonzero holomorphic $1$-form. We work on the area-one locus
$\mathcal H_1(1,1)$, where $X$ has genus two and $\omega$ has two simple
zeros. A direction on $X$ determines both a straight-line flow and
a Teichm\"uller ray. For almost every $X$ we determine the Hausdorff
dimension of the directions in which the flow fails to be ergodic for flat
area. We also ask how slowly a divergent ray based at $X$ can leave
compact subsets of moduli space.

For a direction $\theta\in\mathbb{RP}^1$, let $\phi_\theta^s$ denote the directional straight-line flow on $(X,\omega)$, and let $\mu_X$ be the normalized flat area measure. A direction $\theta$ is called \textit{ergodic} if $\phi_\theta^s$ is ergodic with respect to $\mu_X$, and \textit{uniquely ergodic} if $\mu_X$ is the unique $\phi_\theta^s$-invariant Borel probability measure. In 1986, Kerckhoff-Masur-Smillie \cite{KMS} showed that, for any translation
surface, almost every direction is uniquely ergodic.
We write $\mathrm{NE}(X)$ for the set of directions that are not ergodic with respect to $\mu_X$, and $\mathrm{NUE}(X)$ for the set of directions that are not uniquely ergodic. Then
$\mathrm{NE}(X)\subseteq\mathrm{NUE}(X)$,
and Masur's upper bound gives
$\dim_H\mathrm{NE}(X)
\leq
\dim_H\mathrm{NUE}(X)
\leq \frac12$ \cite{Masur1992}.

\begin{theorem}\label{thm:main}
For Masur--Veech almost every $X\in\mathcal H_1(1,1)$, one has
$$\dim_H\NE(X)=\dim_H\NUE(X)=1/2.$$
\end{theorem}

The almost-everywhere equality for $\NUE$ in $\mathcal H_1(1,1)$ follows
also from the hyperelliptic-stratum theorem of Chaika and Masur
\cite{ChaikaMasur}. Athreya and Chaika \cite{AthreyaChaika} treat
$\mathcal H(2)$. To obtain the equality for $\NE$ we construct a set
of dimension $1/2$ on which flat area is nonergodic.

Our second question concerns the rate of escape of a single ray from a
fixed translation surface. Let $\mathcal M_2$ be the moduli space of
closed genus-two Riemann surfaces.
The forgetful map
\[
 \pi\colon\mathcal H_1(1,1)\longrightarrow\mathcal M_2,\qquad
 (S,\omega)\longmapsto [S],
\]
sends a translation surface to the conformal isomorphism class of its
underlying surface. It also forgets any labels on zeros or splittings.
We use the quotient Teichm\"uller distance
$d_{\mathcal M_2}([S],[S'])=\tfrac12\inf_f\log K(f)$, where $f$ ranges over orientation-preserving quasiconformal homeomorphisms $S\to S'$
and $K(f)$ is the maximal dilatation. Write $X_s^\theta$ for the
projection under $\pi$ of the unit-speed Teichm\"uller ray from $X$
contracting the direction $\theta$. A ray is \textit{divergent} if it eventually leaves every
compact subset of $\mathcal M_2$.

Masur's logarithmic law \cite{Masur1993} gives the scale of excursions
in a typical direction. For every fixed $(X,\omega)\in\mathcal H_1(1,1)$ and
Lebesgue almost every $\theta\in\mathbb{RP}^1$,
\[
  \limsup_{s\to\infty}
  \frac{d_{\mathcal M_2}(\pi(X),X_s^\theta)}{\log s}=\tfrac12.
\]

McMullen asked whether a Teichm\"uller ray whose vertical foliation
fails to be uniquely ergodic can diverge at a sublinear rate.
Cheung constructed such rays on cyclic torus covers under a Diophantine
condition on the displacement of the branch points
\cite[Theorem~1]{cheungslow}. On the same family of covers, whenever
the displacement is nontorsion, Cheung also showed that for every
$R(s)\to\infty$ there is a divergent ray whose distance from its
initial point is at most $R(s)$ for all sufficiently large $s$
\cite[Theorem~2]{cheungslow}. We ask whether this prescribed rate of
escape can be realized on almost every fixed $X\in\mathcal H_1(1,1)$.

\begin{theorem}[Arbitrarily slow divergence]\label{thm:slow}
There is a conull set $\mathcal G\subset\mathcal H_1(1,1)$ for
Masur--Veech measure with the following property. For every $X\in\mathcal G$
and every function $R\colon[0,\infty)\to(0,\infty)$ with $R(s)\to\infty$,
there is a direction $\theta=\theta(X,R)\in\mathbb{RP}^1$ such that
\[
  \lim_{s\to\infty} d_{\mathcal M_2}(\pi(X),X_s^\theta)=\infty,
  \qquad
  d_{\mathcal M_2}(\pi(X),X_s^\theta)\le R(s)
  \quad\text{for all sufficiently large }s .
\]
\end{theorem}

The two conclusions hold on the intersection of their conull sets.

\paragraph{Splittings and the dimension bound.}
Both constructions use decompositions of a fixed translation surface into
two slit tori. Every surface in $\mathcal H(1,1)$ is obtained by cutting
two flat tori $T_i=\mathbb R^2/L_i$ along embedded segments of the same
holonomy $w$ and gluing their banks crosswise. We denote a splitting by
$(L_1,L_2,w)$. Suitable Dehn twists give further splittings of the same
surface \cite[Sections~2--3]{CheungMasur}. For a sequence of splittings
with limiting slit direction $\theta$, the Masur--Smillie criterion
\cite{MasurSmillie}, in the splitting form of \cite[Theorem~2.1]{CheungMasur},
gives nonergodicity when the areas exchanged
at successive steps are summable, the component areas stay bounded away
from zero, and the slit components perpendicular to $\theta$ tend to zero.

Wei and Yang \cite[Theorem~1.2]{WeiYang} use a related splitting construction to prove that, for a positive nonsquare discriminant \(D\) of a real quadratic order, every surface \((X,\omega)\in E_D\subset\mathcal H(1,1)\) satisfies
\[
\dim_H\operatorname{NUE}(X)=\frac12,
\]
except when \(D=5\) and \((X,\omega)\) lies in the \(\mathrm{GL}_2^+(\mathbb R)\)-orbit of the regular decagon.
For the splittings used in their induction, the two tori are related by an isogeny, and the primitive twisting vectors \(v_i^n\in L_i^n\) satisfy \(v_2^n=\lambda_n v_1^n\), where \(\lambda_n\) ranges over a finite set determined by the chosen splitting type. In the construction of Theorem~\ref{thm:main} the primitive twisting vectors are nonparallel.

To count the available twists, normalize each torus lattice by its area
$A_i=\covol(L_i)$. The pair
\[
 z=(A_1^{-1/2}L_1,A_2^{-1/2}L_2)
 \in G/\Gamma,\qquad
 G=\mathrm{SL}_2(\mathbb R)^2,\quad
 \Gamma=\mathrm{SL}_2(\mathbb Z)^2,
\]
depends on the splitting. The diagonal horocycle acts by
$(u_b,u_b)$, where $u_b=\left(\begin{smallmatrix}1&b\\0&1\end{smallmatrix}\right)$.
The effective equidistribution theorem of Lindenstrauss, Mohammadi, and
Wang \cite[Theorem~1.1]{LindenstraussMohammadiWang}, stated in
Section~\ref{sec:analytic}, applies to expanding arcs of this flow.
A splitting is \emph{normal} when its lattices satisfy the thickness and
periodic-orbit conditions of Definition~\ref{def:normal-input}. At each
normal input with slit length $W$, Section~\ref{sec:geometry} constructs
at least $cW^t/(\log W)^2$ candidate children by the twist \eqref{eq:twists}.
Each child is tested for normality on arrival.

A normal vertex divides its incoming mass equally among all its candidate
children. A child that fails the test loses its share. Let $\nu_n$ be
the arrival measure at depth $n$, averaged over initial splittings
$Z\in\Omega$, and let $B$ be the set of nonnormal inputs. Since every
strict ancestor of an arriving vertex has passed its test, $\nu_n(B)$
counts exactly the mass lost for the first time at depth $n$. If $s(Z)$
is the total surviving mass from $Z$, Section~\ref{sec:survival} gives
\begin{equation}\label{eq:intro-mass-balance}
 \int_\Omega s(Z)\,d\mu_\Omega(Z)
 =1-\sum_{n\ge0}\nu_n(B).
\end{equation}

Section~\ref{sec:periods} estimates the losses in the initial period
coordinates. For each fixed integer history, the periods of the current
loops, their complements, and the slit give a volume-preserving change
of variables. The complementary periods can be parametrized by their
longitudinal coefficients and the component areas, again with Jacobian
one. Integrating over the areas and summing with the original branching
weights bounds the loss from a short lattice vector in
Subsection~\ref{sec:short-loss}. Near a periodic diagonal orbit the two
lattices contain a pair of nearly parallel vectors which become short
during a common time interval. Subsection~\ref{sec:periodic} integrates
this simultaneous cusp event in the two areas. The choice of parameters
in Section~\ref{sec:budget} makes the total loss in
\eqref{eq:intro-mass-balance} less than one.

For a positive-measure set of roots, the surviving paths therefore carry
positive mass. The splitting criterion gives nonergodicity in the limiting
direction of each such path. Separation of sibling directions and the bounds on the
original branching weights give the Frostman estimate in
Section~\ref{sec:dimension}. Letting $t\to0$ with $\varepsilon=t^3$
and using $\mathrm{SL}_2(\mathbb R)$-ergodicity gives the lower bound
$1/2$ in Theorem~\ref{thm:main}.

\paragraph{Slow divergence.}
Cheung's proof of \cite[Theorem~2]{cheungslow} uses his Proposition~6.1
to choose a sequence of slits. Here Proposition~\ref{prop:prescribed-slits}
gives a sequence on almost every $X\in\mathcal H_1(1,1)$. Its slit lengths
$W_n=|w_n|$ and determinants $d_n=|w_{n-1}\times w_n|$, where
$w\times w'=\det(w,w')$, define a piecewise linear function $\Lambda$.
At its successive minima $(t_n,m_n)$ the moduli-space distance at time
$t_n/2$ is $m_n/2+O_X(1)$. Between $t_n/2$ and $t_{n+1}/2$ the distance
is at most $M_n/2+O_X(1)$, where $M_n$ is the intervening maximum of
$\Lambda$. We keep $d_n$ in its present band until the prescribed rate
permits a move to the next smaller band.
Proposition~\ref{prop:slit-profile} converts these estimates into
divergence and the distance bound of Theorem~\ref{thm:slow}.

\textbf{AI assistance.} ChatGPT 6.1 sol was used to assist in checking the calculations and estimates for bad inputs in the period coordinates of the initial splittings, and to proofread and improve the exposition. The author takes responsibility for the mathematical content and the final text.

\section{Effective equidistribution and its obstruction}\label{sec:analytic}
Let $G=\SL_2(\R)^2$, $\Gamma=\SL_2(\Z)^2$,
$\mathscr X=G/\Gamma$, and $H=\{(g,g):g\in\SL_2(\R)\}$.
Write $m_{\mathscr X}$ for product Haar probability measure. For a
unimodular lattice $L$, put $\sys(L)=\min_{0\ne v\in L}|v|$, and
for $z=(L_1,L_2)$ put $m(z)=\min_i\sys(L_i)$.
We use Euclidean vector norms, operator matrix norms, and the
quotient of a fixed right-invariant group metric. The injectivity
radius $\inj(z)$ is truncated at $1$. Set
$a_s=\diag(e^{s/2},e^{-s/2})$ and
$u_b=\left(\begin{smallmatrix}1&b\\0&1\end{smallmatrix}\right)$;
these matrices act diagonally. An $H$-orbit is \emph{periodic} if
it is closed and has finite invariant volume.

The counting argument uses an expanding unit horocycle, exactly
of the form treated by the following theorem. We include the
sufficient injectivity threshold given in its proof. The exponent
$A$ is enlarged to absorb fixed norm and metric comparisons, and
$\kappa$ denotes the exponent called $\kappa_1$ in the source.
The Sobolev norm $\Sadm$ is controlled for our counting functions
in Lemma~\ref{lem:relocation}.

\begin{theorem}[{\cite[Theorem~1.1 and (14.2)]{LindenstraussMohammadiWang}}]
\label{thm:LMW}
There are constants $A\ge1$, $\kappa>0$, $C_*>0$, $R_*>1$,
and a Sobolev norm $\Sadm$, depending only on $\mathscr X$, with
the following property. For $z\in\mathscr X$ and parameters
\begin{equation}\label{eq:LMW-input-threshold}
 R\ge\max\{R_*,C_*\inj(z)^{-2}\},\qquad Q\ge R^A,
\end{equation}
at least one of the following holds:
\begin{enumerate}
\item For every $f\in C_c^\infty(\mathscr X)$,
\begin{equation}\label{eq:LMW-equidistribution}
 \left|\int_0^1 f(a_{\log Q}u_bz)\,db
       -\int_{\mathscr X}f\,dm_{\mathscr X}\right|
 \le \Sadm(f)R^{-\kappa}.
\end{equation}
\item There is a periodic $H$-orbit $\mathcal O$ such that
\begin{equation}\label{eq:LMW-periodic}
 \vol(\mathcal O)\le R,\qquad
 \dist(z,\mathcal O)\le\frac{R^A(\log Q)^A}{Q}.
\end{equation}
\end{enumerate}
\end{theorem}

Define the tube radius and periodic obstruction by
\begin{align}
 \rho(Q,R)&=\frac{R^A(\log Q)^A}{Q},
 \label{eq:periodic-tube-radius}\\
 \mathscr B(Q,R)&=
 \bigcup_{\substack{\mathcal O\text{ periodic }H\text{-orbit}\\
                    \vol(\mathcal O)\le R}}
 \{z\in\mathscr X:\dist(z,\mathcal O)\le\rho(Q,R)\}.
 \label{eq:comparison-bad}
\end{align}
The union is measurable. Each periodic diagonal orbit contains
$(\Z^2,d^{-1/2}M\Z^2)$, where $M$ has integral entries with
greatest common divisor one and $\det M=d>0$. These matrices
form a countable set, and distance to a fixed closed orbit is
continuous.

\begin{proposition}[Effective averaging at thick inputs]
\label{prop:refined-dichotomy}
For a sufficiently large fixed $K$, sufficiently large $R$, and
$Q\ge R^A$, every $z\notin\mathscr B(Q,R)$ with
$m(z)\ge KR^{-1/4}$ satisfies
\begin{equation}\label{eq:effective-average}
 \left|\int_0^1f(a_{\log Q}u_bz)\,db
       -\int_{\mathscr X}f\,dm_{\mathscr X}\right|
 \le C\Sadm(f)R^{-\kappa}
 \qquad(f\in C_c^\infty(\mathscr X)).
\end{equation}
\end{proposition}
\begin{proof}
The required injectivity estimate follows from reduced lattice
bases. They represent $z=g\Gamma$ with
$\|g^{\pm1}\|\le C/m(z)$. For every nonidentity $\gamma\in\Gamma$,
the matrix $\gamma-I$ has a nonzero integral entry, so
$\|g\gamma g^{-1}-I\|
\ge\|\gamma-I\|/(\|g\|\|g^{-1}\|)\ge c\,m(z)^2$.
Comparison with the group metric near the identity gives
\begin{equation}\label{eq:injectivity-systole-comparison}
 \inj(z)\ge c\,m(z)^2.
\end{equation}
Consequently $C_*\inj(z)^{-2}\le C_* c^{-2} K^{-4}R$. Choosing $K$
large enough makes this at most $R$. The hypotheses of
Theorem~\ref{thm:LMW} now hold, and exclusion of
$\mathscr B(Q,R)$ leaves its equidistribution alternative.
\end{proof}

The criterion can fail when an input lattice is too thin or when the
input lies in a tube around a small periodic orbit.
Section~\ref{sec:averaged-obstructions} estimates the incoming mass
of these two events along the splitting tree.
\section{Many good children from one twist}\label{sec:geometry}
For $u,v\in\R^2$, write $u\times v=\det(u,v)$.
A \emph{slit} in a flat torus is an embedded oriented straight segment;
its holonomy is the displacement vector $w$ of a lift to $\R^2$.
We use $w$ for both the slit and its holonomy.
Cut two flat tori $\R^2/L_1$ and $\R^2/L_2$ along slits with the same
holonomy $w$, and glue their slit sides crosswise by translations.
A \emph{splitting} $S=(L_1,L_2,w)$ records this ordered decomposition
of the resulting surface into slit-torus pieces $T_1,T_2$.
Their areas are $A_i=\covol(L_i)$, with $A_1+A_2=1$; throughout,
$A_i\in[a,1-a]$ for a fixed $a>0$.

\begin{samepage}
A \emph{loop} is an oriented simple closed geodesic on a torus.
Its holonomy is a primitive vector of the torus lattice.
Conversely, a primitive vector specifies an oriented free homotopy
class, or parallel family of loops, rather than a unique curve.
We choose a loop $v_1\in L_1^{\pr}$ and its \emph{partner}
$v_2\in L_2^{\pr}$; both are loops in this sense.
We use $v_i$ for the holonomy and, when a curve is required,
a representative of its loop class. All loop counts below count
primitive holonomy vectors.
The windows below guarantee representatives disjoint from the slit.
Here $d$ is angular distance on $\R P^1$, and $R_\theta$ denotes
rotation through angle $\theta$.\par
\end{samepage}

The argument has two parts. The signed windows first make every
selected pair a geometrically valid child. We then count enough
first loops and show that all but a vanishing fraction admit many
partners. Only this last step uses effective equidistribution.

Fix $1<r=1+t<2$ and $\eps>0$, and put $\gamma=r(1+\eps)$. For $W=|w|>1$, set
\begin{equation*}
 V=W^r,\quad U=V^{1+\eps}=W^\gamma,\quad
 \delta=d_0/\log V.
\end{equation*}
For $u\ne0$, put $e_u=u/|u|$, $P_u(v)=e_u\cdot v$, and
$T_u(v)=e_u\times v$. Define the first-loop window by
\begin{equation}\label{eq:firstwindow}
 K_{w}=\left\{v_1\in\R^2:
 \begin{aligned}
 \ell_- V&\le P_{w}(v_1)\le \ell_+ V,\\
 \frac{x_-}{WV^\varepsilon\log V}&\le T_{w}(v_1)\le\frac{x_+}{WV^\varepsilon\log V}
 \end{aligned}\right\}.
\end{equation}
For each $v_1\in L_1^{\pr}\cap K_w$, define its partner window by
\begin{equation}\label{eq:partnerwindow}
 K_{v_1}=\left\{v_2\in\R^2:
 \begin{aligned}
 U&\le P_{v_1}(v_2)\le3U/2,\\
 -\delta/V&\le T_{v_1}(v_2)\le-\delta/(2V)
 \end{aligned}\right\}.
\end{equation}
The partners are the vectors $v_2\in L_2^{\pr}\cap K_{v_1}$. All window constants are fixed
independently of $W$, so $|v_1|\asymp V$ and $|v_2|\asymp U$. Put
$\delta_{12}:=-v_1\times v_2\asymp\delta$ and
$X:=w\times v_1\asymp(V^\eps\log V)^{-1}$.
The positive longitudinal ranges fix the orientations; the lower
determinant bounds will keep both new slit pieces nondegenerate.

Choose positive complements $u_i\in L_i$ with $v_i\times u_i=A_i$, taking $u_1$ reduced. Write
\begin{equation}\label{eq:partnerdecomp}
 v_2=\alpha v_1-(\delta_{12}/A_1)u_1,
 \quad\alpha\asymp V^\eps,
 \quad Y:=w\times u_1=O(X+W/V)=o(1).
\end{equation}
Choose $x_-/d_0$ sufficiently large that the lower bound for
$\alpha X$ exceeds ten times the largest allowed $\delta_{12}$.
Then shrink $x_-,x_+,d_0$ together, preserving their ratios, to
meet the fixed area margins.

Use the single twist
\begin{equation}\label{eq:twists}
 \begin{split}
 w^+&=w+v_1+v_2,\\
 L_1^+&=\Z v_1+\Z(u_1-v_2),\qquad
 L_2^+=\Z v_2+\Z(u_2-v_1).
 \end{split}
\end{equation}
Their areas are $A_1^+=A_1+\delta_{12}$ and $A_2^+=A_2-\delta_{12}$.
We use $s=1$ for the plus sign in the slit update. Since $v_i\times w<0$,
this is $k=-1$ in the right-twist convention of \cite[\S3]{CheungMasur}.

\begin{lemma}\label{lem:geometry}
With the preceding coefficient choices, the twist is legal for sufficiently large $W$, and
\begin{align}
 w^+\times v_1&=X+\delta_{12}\asymp\delta,\label{eq:crossv}\\
 w^+\times v_2&=\alpha X-\delta_{12}Y/A_1-\delta_{12}\asymp\delta>0,\label{eq:crossp}\\
 |w^+|&\asymp W^\gamma,\qquad
 d([w^+],[w])\le C\delta/(WU),\label{eq:turn}\\
 \operatorname{area}(T_1\triangle T_1^+)&\le C\delta.\label{eq:exchange}
\end{align}
The holonomies of the loop and its partner remain primitive in the
child lattices.
\end{lemma}
\begin{proof}
Put $X_2=w\times v_2=\alpha X-\delta_{12}Y/A_1$ by
\eqref{eq:partnerdecomp}. Since $X=o(\delta)$, $Y=o(1)$,
$\alpha X\asymp\delta$ and $\alpha X\ge10\delta_{12}$,
we have $0<X<A_1$, $0<X_2<A_2$ and $X_2-\delta_{12}\asymp\delta>0$
for large $W$. Moreover,
\[
 w^+\times v_1=X+\delta_{12},\qquad
 w^+\times v_2=X_2-\delta_{12}.
\]
This proves \eqref{eq:crossv} and \eqref{eq:crossp}. The primitive
vectors $v_i$ have compatible orientations, and $w,w^+$ lie on the
same side of each line $\R v_i$. The twist criterion of Cheung and
Masur \cite[Lemma~3.1]{CheungMasur} therefore gives a splitting of the
same surface with slit $w^+$. Their area estimate
\cite[Lemma~3.3]{CheungMasur} gives
$\operatorname{area}(T_1\triangle T_1^+)\le 2X+\delta_{12}=O(\delta)$.

For the lattice bases, write $a_i,b_i$ for the homology classes with
periods $v_i,u_i$ on the $i$th torus, so $a_i\cdot b_i=1$.
The twist curve has class $c=a_1+a_2$ with this orientation.
The slit crosses it once with intersection number $+1$ since
$w\times v_i>0$. Thus the twist adding $v_1+v_2$ to the slit acts by
$x\mapsto x+(x\cdot c)c$ on homology. It fixes $a_i$ and sends
$b_i$ to $b_i-c$. Adding $a_i$ to the latter generator gives the
basis with periods $(v_i,u_i-v_{3-i})$ in \eqref{eq:twists},
so $v_i$ remains primitive.

Finally $|v_2|\asymp U$ dominates $|v_1|+|w|$, giving $|w^+|\asymp U$.
Since $w\times w^+=X+X_2=O(\delta)$, the angle between the slit
directions is $O(\delta/(WU))$, as asserted in \eqref{eq:turn}.
\end{proof}

\begin{lemma}\label{lem:separation}
Distinct primitive pairs in the signed windows give distinct children
under \eqref{eq:twists}, with direction separation at least $c/U^2$.
\end{lemma}
\begin{proof}
There are two kinds of pairs to distinguish.  First let the initial
loops $v_1,v_1'\in L_1^{\rm pr}$ be different.  Their positive longitudinal
coordinates rule out opposite signs; parallel primitive vectors
would be equal.  Thus
$|v_1\times v_1'|\ge A_1$, and their lengths are $\asymp V$, giving
angular separation at least $c/V^2$.
By \eqref{eq:crossv}, a child lies within $C\delta/(VU)=o(V^{-2})$
of its first loop.  The children belonging to different first loops
therefore lie in disjoint angular clusters.

Now fix $v_1$ and take distinct partners $v_2,v_2'$.
They are positive primitive vectors in $L_2$, so
$|v_2\times v_2'|\ge A_2\ge a$. Their directions are therefore
separated by at least $c/U^2$. By \eqref{eq:crossp}, each child
lies within $C\delta/U^2$ of its partner direction.
Since $\delta\to0$, the children retain separation at least
$c'/U^2$. Together with the first-loop clusters, this proves
both separation and distinctness.
\end{proof}

\subsection{Counting available children and good partners}\label{sec:count}
The counting argument uses two determinant-one changes of coordinates.
The common frame aligns the slit with the horizontal direction; dividing
by $\sqrt{A_i}$ then gives two lattices of covolume one:
\begin{equation}\label{eq:common}
 \begin{aligned}
 G_w&=\diag\!\left((WU\log W)^{-1/2},(WU\log W)^{1/2}\right)
       R_{-\arg w},\\
 \Lambda_i&=A_i^{-1/2}G_wL_i.
 \end{aligned}
\end{equation}
For a first loop $v_1$, the partner frame is
$T_{v_1}^0=\diag(\sqrt{\delta/(VU)},\sqrt{VU/\delta})R_{-\arg v_1}$.
It turns the partner box into a square. These two changes of coordinates
will be related explicitly below.

Fix $0<\eta<1/[2(2A+2)]$, where $A$ is the LMW exponent from
Section~\ref{sec:analytic}. The expansion and error parameters are
\begin{equation}\label{eq:countscales}
 Q=\frac{V}{\delta W\log W}=\frac{r}{d_0}W^t,
 \qquad R=W^{\eta t}.
\end{equation}
A first-loop hit will produce a vector of length
$O(\sqrt{\delta V/U})$ in the first orbit lattice. Failure of the
partner count will produce one of length $O(\sqrt{V/(\delta U)})$
in the second. The product of these two radii is
$V/U=W^{-r\eps}$, which tends to zero.

We use the following primitive-point estimate, stated for lattices
of arbitrary covolume.

\begin{lemma}[{\cite[Lemma~4.3]{WeiYang}}]\label{lem:primitive-square}
Fix $K_{\mathrm{sq}}\ge1$. There exist constants
$A_0=A_0(K_{\mathrm{sq}})>1$ and $C_0=C_0(K_{\mathrm{sq}})>1$
with the following property. Let $L\subset\R^2$ be a lattice,
let $\Delta=\covol(L)$, and let $K\subset\R^2$ be a square
of side length $a$. If $K\subset B(0,K_{\mathrm{sq}}a)$ and
$\sys(L)\ge A_0\Delta/a$, then
$\frac{a^2}{C_0\Delta}\le\#(L^{\pr}\cap K)\le\frac{C_0a^2}{\Delta}$.
Here a vector $v\in L$ is primitive if $v\notin mL$ for every
integer $m\ge2$.
\end{lemma}

Let $\ell_{-b}=\left(\begin{smallmatrix}1&0\\-b&1\end{smallmatrix}\right)$
and $D_Q=\diag(Q^{-1/2},Q^{1/2})$. In coordinates $w=(W,0)$, set
$x(b)=(D_Q\ell_{-b}\Lambda_1,D_Q\ell_{-b}\Lambda_2)$ and
$b_{v_1}=WU\log W\,(v_{1,y}/v_{1,x})$.
The centers $b_{v_1}$ lie in the fixed interval
$J=[x_-/(r\ell_+),x_+/(r\ell_-)]$.
Let $J_0$ be a fixed enlargement containing all complete test
intervals defined below. Choose a fixed finite set $\mathcal J$
containing $0$ such that
$J_0\subseteq\bigcup_{b_j\in\mathcal J}(b_j+[0,1])$.
Choose this cover uniformly for $1<r<2$, inside one fixed bounded interval.
Let $k$ be the common quarter-turn satisfying
$kD_Q\ell_{-b}k^{-1}=a_{\log Q}u_b$, and put
$z_j=u_{b_j}k(\Lambda_1,\Lambda_2)$.
All matrices $u_{b_j}k$ and their inverses have fixed bounded norms.
We will apply Proposition~\ref{prop:refined-dichotomy} at each
$z_j$ with expansion $Q$. Choose $K$ sufficiently large to absorb these
bounded shifts in Proposition~\ref{prop:refined-dichotomy}, and set
\begin{equation*}
 \sigma(W)=KR^{-1/4}=K W^{-\eta t/4}.
\end{equation*}

The next two definitions concern different levels: normality describes
the input splitting, whereas goodness describes a chosen first loop.

\begin{definition}[Normal inputs]\label{def:normal-input}
A splitting is \emph{normal} if
\begin{equation}\label{eq:normal-input}
 \begin{gathered}
 \min_{i=1,2}\sys(\Lambda_i)\ge\sigma(W),\\
 z_j\notin\mathscr B(Q,R)
 \quad\text{for every }b_j\in\mathcal J.
 \end{gathered}
\end{equation}
\end{definition}

\begin{definition}[Good first loops]\label{def:good-core}
Fix a sufficiently large constant $H_{\rm good}$, independent of the
splitting and its height. A primitive first loop $v_1\in L_1$ in
\eqref{eq:firstwindow} is \emph{good} if
\begin{equation}\label{eq:good-core}
 \lambda_1(T_{v_1}^0L_2)\ge H_{\rm good}A_2\sqrt{\frac{V}{\delta U}}.
\end{equation}
Otherwise it is \emph{bad}.
\end{definition}

The first-lattice thickness bound supplies enough first loops.
Thickness of both lattices ensures the injectivity threshold in
Theorem~\ref{thm:LMW}; goodness then supplies enough partners.

\begin{lemma}\label{lem:input-consequences}
Assume $r\eps<(1-\eta/2)t$. At sufficiently large height, the
thickness condition $\sys(\Lambda_1)\ge\sigma(W)$ implies
\begin{equation}\label{eq:first-core-counting-condition}
 \lambda_1(G_wL_1)\ge H_{\rm count}A_1\frac{\sqrt{WU\log W}}{V},
\end{equation}
where $H_{\rm count}$ is a fixed constant large enough for
Lemma~\ref{lem:primitive-square} in the first-loop window.
A normal input satisfies \eqref{eq:effective-average} on every
unit interval of the chosen cover.
\end{lemma}
\begin{proof}
The common frame $G_w$ turns the first-loop window into a rectangle
whose side lengths are both comparable to $V/\sqrt{WU\log W}$.
It contains an inner square of side $c_{\rm in}V/\sqrt{WU\log W}$.
This square lies within a fixed multiple of its side length from
the origin. Taking $H_{\rm count}\ge A_0(K_{\rm sq})/c_{\rm in}$
meets the hypothesis of Lemma~\ref{lem:primitive-square} for
a lattice of covolume $A_1$.

The assumed thickness gives
$\lambda_1(G_wL_1)=\sqrt{A_1}\lambda_1(\Lambda_1)
\ge\sqrt{A_1}\sigma(W)$.
Since $A_1\in[a,1-a]$, it is enough that
$V\sigma(W)/\sqrt{WU\log W}$ tend to infinity. The scales give
$V\sigma(W)/\sqrt{WU\log W}
\asymp W^{((1-\eta/2)t-r\eps)/2}/\sqrt{\log W}$,
which tends to infinity by the stated strict inequality. This proves
\eqref{eq:first-core-counting-condition}.

For the averaging assertion, $\eta A<1$ implies
$Q\asymp W^t\ge R^A$ at large height.
For a normal input, the bounded shifts give
$m(z_j)\ge cK R^{-1/4}$ for every $j$. Our choice of $K$
meets the thickness threshold in
Proposition~\ref{prop:refined-dichotomy}; the definition also
excludes $\mathscr B(Q,R)$ at each $z_j$. Thus effective
averaging applies on every unit interval of the fixed cover.
\end{proof}

Failure of the thickness condition is exactly the event
$\min_i\sys(\Lambda_i)<\sigma(W)$, estimated in
Subsection~\ref{sec:short-loss}. The periodic-tube obstruction
is estimated in Subsection~\ref{sec:periodic}.

\begin{lemma}\label{lem:counts}
If the first lattice satisfies \eqref{eq:first-core-counting-condition}, the full
rectangle \eqref{eq:firstwindow} contains
$N_1\ge c_1Q\delta V/U=c_1V^2/(WU\log W)$ primitive first loops. Every good loop has at least
$c_0\delta U/V$ primitive partners in $K_{v_1}$, for a fixed $c_0>0$.
Let $N_{\rm bad}$ count the bad first loops. For each such $v_1$ there is a
primitive vector $v_{\min}\in L_2$ with
$|T_{v_1}^0v_{\min}|\le C\sqrt{V/(\delta U)}$.
\end{lemma}
\begin{proof}
Apply Lemma~\ref{lem:primitive-square} to the inner square of the
first-loop rectangle in the $G_w$ frame.
Its side length is $\asymp V/\sqrt{WU\log W}$, its lattice has
covolume $A_1$, and \eqref{eq:first-core-counting-condition} supplies the required
systole bound. Since $A_1\in[a,1-a]$, this gives
$N_1\ge c_1V^2/(WU\log W)=c_1Q\delta V/U$.

For the partner count, consider the strict inner box defined by
$9U/8\le P_{v_1}(v_2)\le11U/8$ and
$-7\delta/(8V)\le T_{v_1}(v_2)\le-5\delta/(8V)$.
The determinant-one map $T_{v_1}^0$ sends it to a square of side
$\tfrac14\sqrt{\delta U/V}$ in a lattice of covolume $A_2$.
The square lies within seven times its side length of the origin.
Choose $H_{\rm good}\ge4A_0(7)$. Then \eqref{eq:good-core}
is precisely a sufficient lower bound on the systole for
Lemma~\ref{lem:primitive-square}, which gives
$\#(L_2^{\pr}\cap K_{v_1})\ge\delta U/(16C_0A_2V)\ge c_0\delta U/V$.

For a bad loop, pull back a shortest nonzero vector of
$T_{v_1}^0L_2$ to $v_{\min}\in L_2$. By definition,
$|T_{v_1}^0v_{\min}|<H_{\rm good}A_2\sqrt{V/(\delta U)}
\le C\sqrt{V/(\delta U)}$.
A shortest vector is primitive. This witness need not lie in the
partner box; its role is to detect failure of the systole condition.
\end{proof}

In slit-aligned coordinates, the common orbit acts on physical
vectors by
\begin{equation*}
 \begin{aligned}
 F_b&=D_Q\ell_{-b}G_w\\
 &=\diag\!\left(\sqrt{\frac{\delta}{VU}},
                 \sqrt{\frac{VU}{\delta}}\right)
   \begin{pmatrix}1&0\\-b/(WU\log W)&1\end{pmatrix}.
 \end{aligned}
\end{equation*}
At $b=b_{v_1}$, the vertical component of $F_bv_1$ vanishes.
For a fixed $0<\varkappa\le1/10$, define
$I_{v_1}=[b_{v_1}-\varkappa/Q,b_{v_1}+\varkappa/Q]$. The exact identity
\begin{equation}\label{eq:windowpersistence}
 F_bF_{b_{v_1}}^{-1}=\begin{pmatrix}1&0\\-Q(b-b_{v_1})&1\end{pmatrix}
\end{equation}
controls the whole test interval by its center.

\begin{lemma}\label{lem:windows}
The test intervals $I_{v_1}$ are pairwise disjoint at sufficiently large
height. On each whole interval, the first primitive hit stays in a
fixed positive-horizontal rectangle scaled by $\sqrt{\delta V/U}$,
and every bad loop's witness stays in a disk of radius
$C\sqrt{V/(\delta U)}$. Every interval lies in $J_0$.
\end{lemma}
\begin{proof}
At the center,
$F_{b_{v_1}}v_1=(\sqrt{\delta/(VU)}v_{1,x},0)$, with
$\sqrt{\delta/(VU)}v_{1,x}\asymp\sqrt{\delta V/U}$.
To compare the witness with this frame, write $\theta=\arg v_1$.
Direct multiplication gives
\begin{equation*}
 F_{b_{v_1}}(T_{v_1}^0)^{-1}
 =\begin{pmatrix}
   \cos\theta&-\dfrac{\delta}{VU}\sin\theta\\
   0&(\cos\theta)^{-1}
  \end{pmatrix}.
\end{equation*}
This matrix and its inverse are uniformly bounded, so the witness
from Lemma~\ref{lem:counts} has length at most
$C\sqrt{V/(\delta U)}$ in the center frame.
For $b\in I_{v_1}$, \eqref{eq:windowpersistence} is a shear with
$|Q(b-b_{v_1})|\le\varkappa$. It therefore preserves the stated
rectangle and disk, after a fixed enlargement.
The factors $A_i^{-1/2}$ used for $x(b)$ change only the constants.

If two intervals overlapped, their first hits would have length
at most $C\sqrt{\delta V/U}$ in the same unimodular lattice.
Their determinant has absolute value either zero or at least one,
whereas the length bounds make it smaller than one.
They must therefore be parallel. Primitivity and the positive
longitudinal convention then force the two holonomy vectors to coincide.
The intervals of distinct loops are consequently disjoint.
Finally, $Q\ge1$, so enlarging $J$ by $\varkappa$ contains every
complete interval, including those centered at endpoints.
\end{proof}

\subsection{Counting bad first loops}
\label{subsec:counting-tests}

The following bound makes the error in
\cite[Theorem~1.1]{LindenstraussMohammadiWang} uniform in the counting
scales at each normal parent. Here the support cutoff is a separate
analytic parameter; its scale will be chosen after applying the bound.

\begin{lemma}\label{lem:relocation}
Fix $c>0$ and, for $0<b\le1$, put
$K_b=\{(\Lambda_1,\Lambda_2):\sys(\Lambda_i)\ge cb, i=1,2\}$.
Define $M_d(f)=\max_{|I|\le d}\|D_If\|_\infty$, where $D_I$ ranges over words in a fixed basis of the product Lie
algebra, including the empty word. There are fixed $C,d,N$ such that
every $f\in C_c^\infty(\mathscr X)$ supported in $K_b$ satisfies
\begin{equation*}
 \Sadm(f)\le Cb^{-L}M_d(f),\qquad L=12+N+4d.
\end{equation*}
\end{lemma}
\begin{proof}
We move each small piece of $f$ into one fixed compact chart.
The norm in \cite[Theorem~1.1]{LindenstraussMohammadiWang} obeys
$\Sadm(g.f)\le C\|g\|^N\Sadm(f)$, where $(g.f)(x)=f(gx)$;
see \cite[\S5, after (5.1)]{LindenstraussMohammadiWang}.
On a fixed compact neighborhood $K$ of $x_*=(\Z^2,\Z^2)$,
continuity in the smooth topology gives
$\Sadm(F)\le C_KM_d(F)$ when $\supp F\subset K$.

For $x\in K_b$, reduced bases give $x=g_xx_*$ with
$\|g_x^{\pm1}\|\le Cb^{-1}$, and
\eqref{eq:injectivity-systole-comparison} gives
$\inj(x)\ge c_0b^2$.
Take $\rho=c_1b^2$, with $c_1$ sufficiently small.
A maximal $\rho$-separated subset of $K_b$ has at most $Cb^{-12}$
points: its disjoint $\rho/2$-balls each have Haar volume at least
$c\rho^6$, while the total volume is one.
Its $\rho$-balls cover $K_b$, and fixed enlargements have bounded
overlap by volume comparison in injective group charts.

Choose a smooth partition with $\sum_i\chi_i=1$ on $K_b$,
$\supp\chi_i\subset B(x_i,2\rho)$, and
$\|D_I\chi_i\|_\infty\le C_Ib^{-2|I|}$.
Put $f_i=\chi_i f$, write $x_i=g_ix_*$, and define
$F_i(z)=f_i(g_i z)$.
Since $\|\operatorname{Ad}(g_i^{\pm1})\|\le Cb^{-2}$,
these supports pull back into $K$ after decreasing $c_1$.
The chain rule gives
$D_ZF_i=(D_{\operatorname{Ad}(g_i)Z}f_i)\circ g_i$, and hence
$M_d(F_i)\le Cb^{-4d}M_d(f)$.
Here $b^{-2d}$ comes from differentiating the cutoffs and another
$b^{-2d}$ from the change of Lie algebra coordinates.
Therefore
$\Sadm(f_i)=\Sadm(g_i^{-1}.F_i)\le Cb^{-N}\Sadm(F_i)
\le Cb^{-N-4d}M_d(f)$.
Summing the at most $Cb^{-12}$ pieces gives the claimed exponent
$L=12+N+4d$.
\end{proof}

\begin{lemma}\label{lem:new-joint-thin}
At every normal parent, let $E$ consist of the parameters $b\in J_0$
for which both $\lambda_1(D_Q\ell_{-b}\Lambda_1)\le C_1\sqrt{\delta V/U}$
and $\lambda_1(D_Q\ell_{-b}\Lambda_2)\le C_2\sqrt{V/(\delta U)}$ hold.
Then $|E|\le C(V/U)^2+C(U/V)^LR^{-\kappa}$, where $L$ is the fixed
exponent in Lemma~\ref{lem:relocation}.
\end{lemma}
\begin{proof}
We majorize the simultaneous short-vector event by smooth
functions to which effective averaging applies.
Choose an even radial bump $h$, equal to one on the unit disk,
supported in the disk of radius two, with $0\le h\le1$, and put
$U_s(L)=\tfrac12\sum_{v\in L^{\pr}}h(v/s)$.
When $s$ is sufficiently small, two independent vectors cannot
both lie in the disk of radius $2s$: their determinant would
have absolute value less than one.
Thus at most one primitive sign pair contributes,
$0\le U_s\le1$, and $U_s=1$ if $\sys(L)\le s$.
Unfolding the primitive-vector sum gives
$\int U_s\,dm=c_hs^2$ for a fixed constant $c_h$.

To make the tests compactly supported, remove a deeper cusp by setting
$\Theta_\tau=(1-U_\tau(\Lambda_1))(1-U_\tau(\Lambda_2))$ and
$f_\tau=U_{C_1\sqrt{\delta V/U}}(\Lambda_1)
U_{C_2\sqrt{V/(\delta U)}}(\Lambda_2)\Theta_\tau$.
These functions are smooth and supported where both systoles
are at least $\tau$, a compact set.
On $E$, the two short-vector factors equal one, so
$\mathbf1_E(b)\le f_\tau(x(b))+1-\Theta_\tau(x(b))$.
For each fixed order, all Lie derivatives of these tests are
uniformly bounded in the three scales: differentiation of
$h(v/s)$ produces polynomials in the bounded variable $v/s$,
and at most one primitive sign pair contributes in each disk.
Lemma~\ref{lem:relocation} therefore gives
$\Sadm(f_\tau)+\Sadm(\Theta_\tau)\le C\tau^{-L}$.
Under product Haar measure, unfolding yields
$\int f_\tau\,dm_{\mathscr X}\le C(V/U)^2$ and
$1-\int\Theta_\tau\,dm_{\mathscr X}\le C\tau^2$.

The radial bump is invariant under the common quarter-turn $k$.
For $b=b_j+s$, $0\le s\le1$, we have
$kx(b)=a_{\log Q}u_s z_j$.
Normality permits effective averaging on this arc.
Apply it to $f_\tau$ and $\Theta_\tau$, subtract the latter
average from the interval length, and sum over the fixed cover.
The preceding inequalities give
$|E|\le C\bigl((V/U)^2+\tau^2+\tau^{-L}R^{-\kappa}\bigr)$.
Choosing $\tau=V/U$ proves the result.
\end{proof}

\begin{proposition}
\label{prop:localcount}\label{prop:fixed-extension}
Assume $r\eps<(1-\eta/2)t$ and $r\eps(L+1)<\eta\kappa t$.
At every sufficiently tall normal input,
\begin{equation}\label{eq:local-bad-fraction}
 \frac{N_{\rm bad}}{N_1}\le C\delta^{-1}
 \left(W^{-r\eps}+W^{r\eps(L+1)-\eta\kappa t}\right)=o(1).
\end{equation}
The fixed twist \eqref{eq:twists} therefore gives at least
$cW^t/(\log W)^2$ distinct legal children, with the geometric
bounds of Lemmas~\ref{lem:geometry} and \ref{lem:separation}.
\end{proposition}
\begin{proof}
Each bad loop supplies, by Lemma~\ref{lem:windows}, a
complete interval of length $2\varkappa/Q$ contained in $E$.
These intervals are disjoint, so
$N_{\rm bad}(2\varkappa/Q)\le |E|$.
Together with $N_1\ge cQ\delta V/U$, this gives
\begin{equation*}
 \frac{N_{\rm bad}}{N_1}
 \le C\frac{U}{\delta V}|E|
 \le C\delta^{-1}\left(\frac{V}{U}
                 +\left(\frac{U}{V}\right)^{L+1}R^{-\kappa}\right).
\end{equation*}
Substituting $V/U=W^{-r\eps}$ and $R=W^{\eta t}$ gives
\eqref{eq:local-bad-fraction}. Its two powers of $W$ decay under
the stated assumptions, even after the factor
$\delta^{-1}=O(\log W)$.

For sufficiently large $W$, at least half the first loops are
therefore good. Each has at least $c\delta U/V$ partners,
so there are at least $cQ(\delta V/U)(\delta U/V)=cQ\delta^2$
primitive pairs, a quantity comparable to $W^t/(\log W)^2$.
Lemma~\ref{lem:geometry} makes every resulting twist legal, and
Lemma~\ref{lem:separation} ensures that these pairs give distinct
children with the required separation.
\end{proof}

At a normal input, the candidate set consists of all children obtained
from good first loops and their primitive partners in $K_{v_1}$.
The children are tested at their own scales when they become inputs.
No assertion that every child is normal is needed.

\section{Arrival measures and first-failure losses}
\label{sec:survival}
\label{subsec:stopped-branches}
Give the root mass one. At each normal splitting, divide its mass equally
among all candidate children. A child that fails its own normality test
receives its share and has no descendants. We compute the total mass of
infinite paths by subtracting the mass lost at each depth.

Fix $0<a<1/4$. Let $\Omega$ consist of marked roots with
$W_0\le |w|<2W_0$, torus areas in $[2a,1-2a]$, and normalized
lattices \eqref{eq:common} in fixed compact period charts of positive
measure. Write $\mu_\Omega$ for the restriction of lifted area-one
period measure to $\Omega$, normalized to mass one
(Lemma~\ref{lem:root-periods}).
By Definition~\ref{def:normal-input}, a splitting fails if it belongs to
$B=B_{\mathrm{thin}}\sqcup B_{\mathrm{per}}$. Here $B_{\mathrm{thin}}$
consists of splittings with $\min_i\sys(\Lambda_i)<\sigma(W)$, and
$B_{\mathrm{per}}$ consists of the remaining splittings with
$z_j\in\mathscr B(Q,R)$ for some $b_j\in\mathcal J$.

A history $\mathfrak h$ of length $n$ records the integer labels of the
$n$ chosen pairs of loops. Its domain $D_{\mathfrak h}\subset\Omega$
consists of roots realizing those choices with all strict ancestors
normal. For $Z\in D_{\mathfrak h}$, write $S_j=S_j^{\mathfrak h}(Z)$
for the splitting after $j$ steps and $b(S_j)$ for its number of
candidate children before they are tested. For $j\ge1$ let
$[W_j,2W_j)$ be the dyadic interval containing $|w(S_j)|$, and use
the fixed root interval at $j=0$. With the parameters of
Section~\ref{sec:budget} and $W_0$ sufficiently large,
Proposition~\ref{prop:fixed-extension} gives the incoming mass
\begin{equation}\label{eq:history-weight}
 p_{\mathfrak h}(Z)=\prod_{j<n}\frac{1}{b(S_j)}
 \le C^n\prod_{j<n}\delta_j^{-2}W_j^{-t},
 \qquad \delta_j=d_0/(r\log W_j).
\end{equation}
Set $p_{\mathfrak h}=0$ off $D_{\mathfrak h}$. The empty history has
domain $\Omega$, weight one and endpoint $Z$. The domains and weights
are Borel because the integer choices and periodic orbits are countable
and their window, systole and orbit-distance tests are Borel.

Define the depth-$n$ arrival measure $\nu_n$ by summing the incoming
masses before testing the endpoint. For every nonnegative Borel $f$,
\begin{equation}\label{eq:arrival-history}
 \int f\,d\nu_n
 =\int_\Omega\sum_{\substack{|\mathfrak h|=n\\Z\in D_{\mathfrak h}}}
 p_{\mathfrak h}(Z) f(S_n^{\mathfrak h}(Z))\,d\mu_\Omega(Z).
\end{equation}
Restricting the sum to a height word $\mathbf W$ defines
$\nu_{n,\mathbf W}$ with the same weights. Put $L_0=\nu_0(B)$ and
$L_n^*=\nu_n(B_*)$ for $n\ge1$ and $*\in\{\mathrm{thin},\mathrm{per}\}$.

\begin{lemma}[Surviving mass]\label{lem:first-failure}
For each root $Z$, the infinite surviving paths carry a finite Borel
measure $\beta_Z$. The paths beginning with $\mathfrak h$ have mass
at most $p_{\mathfrak h}(Z)$. The total mass $s(Z)$ is Borel in $Z$ and
\begin{equation}\label{eq:first-failure-identity}
 \int_\Omega s(Z)\,d\mu_\Omega(Z)
 =1-L_0-\sum_{n\ge1}(L_n^{\mathrm{thin}}+L_n^{\mathrm{per}}).
\end{equation}
\end{lemma}
\begin{proof}
Represent the root by $[0,1)$. At a normal vertex partition its
interval into equal half-open subintervals, one per candidate child
in the order of its integer labels. By \eqref{eq:history-weight},
the interval for $\mathfrak h$ has length $p_{\mathfrak h}(Z)$.
Remove the interval of each failed vertex. Every remaining point
selects an infinite path. Pushing forward Lebesgue measure on these
points gives $\beta_Z$. The preimage of a path cylinder is the
remaining part of its interval, which is Borel and has the stated mass bound.

The removed intervals are disjoint, since each records a first failure.
Thus $1-s(Z)$ is the sum of their lengths, a countable sum of Borel
functions of $Z$. Integrating this sum and applying \eqref{eq:arrival-history}
with $f=\mathbf1_B$ gives \eqref{eq:first-failure-identity}, including
the loss of the whole interval when the root fails.
\end{proof}

\section{Period coordinates and history weights}\label{sec:periods}
To estimate the mass of bad arrivals, we first count the integer histories
with their incoming weights and then estimate the period volume of the
roots realizing each history. The period map $P\colon\R^4\to\R^2$
has a kernel, so the count requires bounds on the homology labels themselves.

\subsection{Root periods and estimates along a history}\label{subsec:initial-periods}
Choose a positively oriented basis $(a_i,b_i)$ on each root torus.
Together they form a symplectic basis of absolute homology. We write
$\omega_{\rm hom}(\mathbf h,\mathbf k)
=\sum_{i=1}^2(h_{2i-1}k_{2i}-h_{2i}k_{2i-1})$
for the intersection form on $\Z^4$. Bold letters are homology labels,
with the Euclidean norms on $\R^4$ and its exterior powers. Write
$P=(P_1,P_2)$ for the matrix of absolute periods and $Z=(P,w_0)$
for the relative periods. The root torus areas are $A_i=\det P_i$.
We write $\mu$ for lifted period measure on $\Sigma=A_1+A_2=1$.

\begin{lemma}[Root period measure]\label{lem:root-periods}
The marked root family $\Omega$ of Section~\ref{sec:survival} has
area-one period measure $\mu(\Omega)\asymp W_0^2$. Every measurable
subset of $\Omega$ of positive measure has positive-measure image
in $\mathcal H_1(1,1)$ under the map forgetting the marking and splitting.
\end{lemma}
\begin{proof}
The four absolute periods and the slit period give local coordinates.
At fixed $w_0$, the map $P_i\mapsto G_{w_0}P_i$ from \eqref{eq:common}
preserves Lebesgue measure on the two columns and preserves $\det P_i$.
It therefore preserves the area-one fiber measure. Choose the normalized
bases $A_i^{-1/2}G_{w_0}P_i$ in fixed compact sets of positive measure
in marked lattice charts, with $2a\le A_i\le1-2a$. On these sets the
shortest lattice lengths of $G_{w_0}L_i$ are bounded below uniformly.
Since $|G_{w_0}w_0|=O(W_0^{(1-\gamma)/2}/\sqrt{\log W_0})$, the slit
embeds in both tori for large $W_0$. In the transformed coordinates
the fiber has fixed positive finite measure independent of $w_0$.
Integrating $d^2w_0$ over $W_0\le |w_0|<2W_0$ gives the asserted mass.
The forgetful map preserves the local period coordinates. A countable
cover by injective period charts gives the assertion about positive measure.
\end{proof}

At depth $j$, the two torus homology lattices $\mathcal L_{i,j}\subset\Z^4$
have symplectically orthogonal spans. For any positive integral basis
$(\mathbf c_i,\mathbf d_i)$ of $\mathcal L_{i,j}$, its bivector
$\mathbf\Delta_{i,j}=\mathbf c_i\wedge\mathbf d_i$ is independent of
the basis, and its norm is the lattice covolume. Along a fixed
history let $\mathbf v_{i,j}$ label the selected loop $v_{i,j}$, and
let $\ell_j=(\mathbf m_j,1)$ be the slit label. Then
$\mathbf m_0=0$ and \eqref{eq:twists} gives
$\mathbf m_{j+1}=\mathbf m_j+\mathbf v_{1,j}+\mathbf v_{2,j}$.
Thus $w_j=Z\ell_j$ and $v_{i,j}=P\mathbf v_{i,j}$ are linear in $Z$.

For $j\ge1$ let $[W_j,2W_j)$ be the dyadic interval containing $|w_j|$,
and keep the root interval $[W_0,2W_0)$ fixed. Write
$D_{\mathfrak h}(\mathbf W)$ for the part of $D_{\mathfrak h}$ with
height word $\mathbf W=(W_0,\ldots,W_n)$. Restrictions to a word
or root sector keep the measure $\mu_\Omega$ and weights $p_{\mathfrak h}$
of \eqref{eq:arrival-history}. For $*\in\{\mathrm{thin},\mathrm{per}\}$
write $L_n^*(\mathbf W)=\nu_{n,\mathbf W}(B_*)$, so that
$L_n^*=\sum_{\mathbf W}L_n^*(\mathbf W)$. Use $V_j=W_j^r$, $U_j=W_j^\gamma$ and
$\delta_j=d_0/(r\log W_j)$ for the corresponding scales.

\begin{lemma}[Height growth and area exchange]\label{lem:height-words}
For each sufficiently large $W_0$ and each $n\ge1$, there are at most
$C^n$ compatible height words of depth $n$. Along each legal history,
\[
 |\log W_{j+1}-\gamma\log W_j|\le C_{\rm ht},\qquad
 \log W_j\asymp\gamma^j\log W_0,\qquad
 \sum_{j<n}\delta_j\le\frac{C}{(\gamma-1)\log W_0}.
\]
Here the recurrence holds for $0\le j<n$, and the height comparison
holds for $0\le j\le n$. The total area exchanged on the first $n$
edges is at most $C\sum_{j<n}\delta_j$. Both torus areas stay in
$[a,1-a]$, uniformly in the word and its depth.
\end{lemma}
\begin{proof}
By \eqref{eq:turn}, $|w_{j+1}|\asymp |w_j|^\gamma$. For a fixed $W_j$,
the possible next lengths therefore meet only boundedly many dyadic
intervals. Taking logarithms gives the first inequality. Iterating it gives
$|\gamma^{-j}\log W_j-\log W_0|\le C_{\rm ht}/(\gamma-1)$.
The bound on $\sum_{j<n}\delta_j$ follows by summing $\gamma^{-j}$.
Summing \eqref{eq:exchange} bounds the total area exchanged by
$C\sum_{j<n}\delta_j<a$ for large $W_0$. Both root areas lie in
$[2a,1-2a]$, so the bound applies inductively at every step.
\end{proof}

Put $\lambda(W)=(W^{1+\gamma}\log W)^{1/2}$ and $\lambda_*=\lambda(W_0)$.
Partition the root directions into $O(\lambda_*^2)$ equal sectors of
width at most $\lambda_*^{-2}$. On the sector centered at $\theta_*$, set
\[
 G_*=\diag(\lambda_*^{-1},\lambda_*)R_{-\theta_*},\qquad
 \bar v=G_*v,\qquad P_*=G_*P,\qquad Z_*=(P_*,\bar w_0).
\]

\begin{lemma}[Periods in a root sector]\label{lem:root-sector}
Uniformly over legal histories with root in a fixed sector,
$\|P_*\|\le C$. Each slit, selected loop and partner $v$ satisfies
\[
 d([v],\theta_*)\le C\lambda_*^{-2},\qquad
 |\bar v|\asymp |v|/\lambda_*.
\]
In particular $|\bar w_0|\le CW_0/\lambda_*$, and the transformed slits
with $W\le |w_j|<2W$ range over planar area at most $CW^2/\lambda_*^2$.
\end{lemma}
\begin{proof}
The turn at step $j$ is $O(\lambda(W_j)^{-2})$ by \eqref{eq:turn}.
The first-loop window \eqref{eq:firstwindow} bounds the angle from
$w_j$ to $v_{1,j}$ by $C/(W_jU_j\log V_j)$, since $U_j=V_j^{1+\eps}$.
By \eqref{eq:partnerwindow} the angle from $v_{1,j}$ to $v_{2,j}$
is at most $C\delta_j/(V_jU_j)$. Both bounds are $O(\lambda(W_j)^{-2})$.
For large $W_0$, Lemma~\ref{lem:height-words} gives
$W_{j+1}\ge 2W_j$, so $\sum_{j<n}\lambda(W_j)^{-2}\ll\lambda_*^{-2}$.
Adding the root sector width proves the angular bound. The components
of $v$ along and across $\theta_*$ are then of sizes $\asymp |v|$
and $O(|v|\lambda_*^{-2})$, respectively. Applying $G_*$ gives the
length comparison and puts the transformed slit shell in a disk of
radius $CW/\lambda_*$.

Finally $\lambda(|w_0|)\asymp\lambda_*$ and
$|\sin(\arg w_0-\theta_*)|\le C\lambda_*^{-2}$. Substitution in
\eqref{eq:common} gives $\|G_*G_{w_0}^{-1}\|\le C$.
The marked root bases $G_{w_0}P$ are bounded on the chosen charts,
so $\|P_*\|\le C$.
\end{proof}

\subsection{Uniform control of the homology labels}
\label{subsec:homology-counts}
The following lemma separates two facts: a loop and its partner are
nearly parallel, but their integer labels are uniformly independent.  This
independence is what makes the later period integrals effective.

\begin{lemma}\label{lem:homology}
Consider the last edge $j=n-1$ of a legal history of length $n\ge1$, with parent scale
$P=W_j$, $V=P^r$, $U=V^{1+\eps}$ and child scale $W=W_{j+1}\asymp U$.
Let $\mathbf v_1,\mathbf v_2$ label the chosen loop $v_1$ and its
partner $v_2$, and put
$M=V/\sqrt{W_0^{1+\gamma}\log W_0}$ and
$N=W/\sqrt{W_0^{1+\gamma}\log W_0}$.
For a sufficiently large root cutoff,
\begin{align}
 |\mathbf v_1|&\asymp M,& |\mathbf v_2|&\asymp N,&
 |\mathbf v_1\wedge\mathbf v_2|&\asymp MN,\label{eq:core-labels}\\
 |\mathbf\Delta_i|&\asymp MN,& |\mathbf m|&\le CN,&
 |\mathbf m_-|&\le C(P/V)M=o(M).\label{eq:plane-labels}
\end{align}
Here $\mathbf\Delta_i$ is the child lattice bivector and
$\mathbf m_-,\mathbf m$ are the parent and child relative coefficients,
with $\mathbf m=\mathbf m_-+s(\mathbf v_1+\mathbf v_2)$ and $s=1$.
Reduced positive parent complements have labels $\mathbf u_1,\mathbf u_2$
satisfying $|\mathbf u_1|\le CM$ and
$\mathbf u_2=\vartheta\mathbf v_2+\mathbf e$ with $|\mathbf e|=o(M)$.
The number $\vartheta$ is the physical longitudinal projection of the
reduced complement to $v_2$, not necessarily an integer.
Constants are uniform in depth, restricted legal domain and frozen
chart; each $o(1)$ tends to zero with the root cutoff, at fixed parameters.
\end{lemma}

\begin{proof}
The key observation is that a large cylinder in a later torus differs
little in area from the corresponding initial torus.  Averaging bounded
coordinate forms over that cylinder will keep its normalized loop label
close to the same initial homology block.

Throughout the proof, \(i\in\{1,2\}\) indexes the torus. Write $T_{i,j}$ for the $i$-th torus at depth $j$, viewed as a subsurface
of the fixed translation surface, and put $A_{i,j}=\operatorname{area}(T_{i,j})$.
An absolute cycle with label $\mathbf v$ and period $v=P\mathbf v$ has frozen period $\bar v=G_*v=P_*\mathbf v$.
All constants below are uniform in depth and in the root chart.

On each initial torus take the constant forms dual to its marked basis.
In a fixed-radius disk containing the short initial slit, subtract
$d(\chi f)$, where $f$ is a local primitive and $\chi$ is a cutoff equal
to one near the slit.  The resulting forms vanish near the slit and
extend by zero over the other torus.  Together they give four closed
forms $\boldsymbol\eta=(\eta_1,\ldots,\eta_4)$ with
$\|\boldsymbol\eta\|_\infty\le C$ in the frozen metric and
$\int_c\boldsymbol\eta=\mathbf v$ for every absolute cycle $c$ with
label $\mathbf v$.
The bound is uniform because the normalized root tori range over
compact sets.

Let $B_i$ be the initial $i$th torus's marked period matrix in this
frame, and let $\iota_i:\R^2\to\R^4$ insert into its coordinate block.
Both $B_i$ and $B_i^{-1}$ are uniformly bounded.  For a unit vector $e$,
\begin{equation}\label{eq:root-form-average}
 \frac1{A_{i,0}}\int_{T_{i,0}}\boldsymbol\eta(e)\,dA
 =\iota_i(B_i^{-1}e).
\end{equation}
Indeed, the cutoff changes a constant form by an exact form, whose
directional integral over the torus is zero.

Let $v$ be a primitive period of $T_{i,j}$ with label $\mathbf v$ and
$0<|w_j\times v|<A_{i,j}$. By the slit-torus decomposition in
\cite[\S3, Fig.~1]{CheungMasur}, the cylinder $C_v$ of parallel closed
geodesics avoiding the slit has complementary parallelogram spanned by
$w_j$ and $v$. Thus its area is $a_v=A_{i,j}-|w_j\times v|$.
Integrating first along its leaves gives
\begin{equation}\label{eq:homology-cylinder-average}
 \frac{\mathbf v}{|\bar v|}
   =\frac{1}{a_v}\int_{C_v}\boldsymbol\eta(e_{\bar v})\,dA,
 \qquad e_{\bar v}=\bar v/|\bar v|.
\end{equation}
By Lemma~\ref{lem:height-words}, $\varepsilon_*:=C/((\gamma-1)\log W_0)$
bounds $C'\sum_{\ell\le j}\delta_\ell$ uniformly in $j$, for $C$ sufficiently large.
For a selected loop or partner, the area-exchange and window bounds give
$\operatorname{area}(C_v\triangle T_{i,0})\le\varepsilon_*$ and
$|a_v-A_{i,0}|\le\varepsilon_*$. Since both areas are bounded below, equations
\eqref{eq:root-form-average}--\eqref{eq:homology-cylinder-average} imply
$\mathbf v/|\bar v|=\iota_i(B_i^{-1}e_{\bar v})+O(\varepsilon_*)$.
Thus a loop's normalized label remains close to its initial torus's
homology block.

The leading vectors for the two tori lie in orthogonal coordinate
blocks and have norms bounded above and below. Their Gram matrix
is uniformly positive definite. The $O(\varepsilon_*)$ errors preserve
this property once the root cutoff is large. Multiplying by the
frozen lengths therefore gives
\begin{equation*}
 \begin{aligned}
 |\mathbf v_{1,j}|&\asymp\frac{V_j}{\sqrt{W_0^{1+\gamma}\log W_0}},&
 |\mathbf v_{2,j}|&\asymp\frac{U_j}{\sqrt{W_0^{1+\gamma}\log W_0}},\\
 |\mathbf v_{1,j}\wedge\mathbf v_{2,j}|
 &\asymp\frac{V_jU_j}{W_0^{1+\gamma}\log W_0}.
 \end{aligned}
\end{equation*}
The loop and its partner may be almost parallel, but their homology labels
remain uniformly independent.  At the last edge $W\asymp U_j$,
so these are exactly \eqref{eq:core-labels}.

We now bound the remaining labels. Let
$\mathcal D_j=V_jU_j/(W_0^{1+\gamma}\log W_0)$ and write
$\mathbf\Delta_{i,j}$ for the parent
torus bivectors. Let $\mathbf u_{i,j}$ be the label of a reduced positive complement $u_{i,j}$ to $v_{i,j}$. The child bases
$(\mathbf v_{1,j},\mathbf u_{1,j}-\mathbf v_{2,j})$ and
$(\mathbf v_{2,j},\mathbf u_{2,j}-\mathbf v_{1,j})$ give
\begin{equation}\label{eq:homology-bivector-update}
 \begin{aligned}
 \mathbf\Delta_{1,j+1}
   =\mathbf\Delta_{1,j}-\mathbf v_{1,j}\wedge\mathbf v_{2,j},\qquad
 \mathbf\Delta_{2,j+1}
   =\mathbf\Delta_{2,j}+\mathbf v_{1,j}\wedge\mathbf v_{2,j}.
 \end{aligned}
\end{equation}
The initial bivectors are bounded, so
$|\mathbf\Delta_{i,j}|\le C(1+\sum_{\ell<j}\mathcal D_\ell)$.
Now $\mathcal D_0=W_0^{r-1}/\log W_0\to\infty$ and
$\inf_j \mathcal D_{j+1}/\mathcal D_j\to\infty$ as the root cutoff increases.  Therefore
\begin{equation}\label{eq:previous-bivector-small}
 \sup_{j\ge0}\frac{1+\sum_{\ell<j}\mathcal D_\ell}{\mathcal D_j}=o(1).
\end{equation}
The newest wedge in \eqref{eq:homology-bivector-update} dominates all
earlier contributions, giving
$|\mathbf\Delta_{i,j+1}|\asymp \mathcal D_j$ and hence the child covolume bounds.

For the slit, $[w_j]-[w_0]$ has absolute label $\mathbf m_j$ and the
forms vanish on $w_0$. Thus $\mathbf m_j=\int_{w_j}\boldsymbol\eta$
and $|\mathbf m_j|\le C|\bar w_j|
\le CW_j/\sqrt{W_0^{1+\gamma}\log W_0}$.
At the last edge this gives $|\mathbf m|\le CN$ and
$|\mathbf m_-|\le C(P/V)M=o(M)$.

Let $J$ be counterclockwise rotation by $\pi/2$.  A reduced positive
complement to $v_{1,j}$ has the form
$u_{1,j}=\theta_jv_{1,j}+A_{1,j}Jv_{1,j}/|v_{1,j}|^2$,
where $|\theta_j|\le\tfrac12$.
Since $|w_j\times u_{1,j}|\le C(\delta_j+W_j/V_j)=o(1)<A_{1,j}$,
it has a closed geodesic representative avoiding the slit.
Integration of the bounded forms along that representative gives
\[
\begin{aligned}
 |\mathbf u_{1,j}|
 \le C|\bar u_{1,j}|
 \le C\left(\frac{V_j}{\sqrt{W_0^{1+\gamma}\log W_0}}
            +\frac{\sqrt{W_0^{1+\gamma}\log W_0}}{V_j}\right)
 \le \frac{CV_j}{\sqrt{W_0^{1+\gamma}\log W_0}}.
\end{aligned}
\]
Here $V_0/\sqrt{W_0^{1+\gamma}\log W_0}
=W_0^{(t-r\eps)/2}/\sqrt{\log W_0}\to\infty$
because $r\eps<t=r-1$.

Finally, write
$u_{2,j}=\vartheta_jv_{2,j}+A_{2,j}Jv_{2,j}/|v_{2,j}|^2$, where
$|\vartheta_j|\le\tfrac12$, and put
$\mathbf e_j=\mathbf u_{2,j}-\vartheta_j\mathbf v_{2,j}$.
Restrict $P_*$ to the second parent homology plane.
This restriction is invertible, has norm at most $C$, and has
two-dimensional Jacobian $A_{2,j}/|\mathbf\Delta_{2,j}|$.
Since $A_{2,j}\ge a$, its inverse has norm at most
$C|\mathbf\Delta_{2,j}|$.  Also
$|P_*\mathbf e_j|\le C\sqrt{W_0^{1+\gamma}\log W_0}/U_j$.
Consequently,
$|\mathbf e_j|\sqrt{W_0^{1+\gamma}\log W_0}/V_j
\le C|\mathbf\Delta_{2,j}|/\mathcal D_j=o(1)$ by
\eqref{eq:previous-bivector-small}.
All estimates are uniform in the legal history, completing the proof.
\end{proof}

\subsection{Counting histories with their incoming weights}
The label bounds hold for legal geometric histories, independently of
ancestor thickness.  The weight bound used next additionally requires
normal ancestors, exactly as imposed by $D_{\mathfrak h}$.
The order matters: first count a containing set of labels over all
sources, then multiply by a uniform weight bound.  A pointwise sum of
probabilities would not control this sum of suprema over different sources.

We use one expression for the accumulated logarithmic and
height-counting overhead:
\begin{equation}\label{eq:history-overhead}
 \mathcal E_n(\mathbf W)=
 \exp\left\{\frac{r\eps}{\gamma-1}\log W_n
              +Cn^2+Cn\log\log W_0+Cn\right\},
\end{equation}
with a fixed sufficiently large $C$.

\begin{lemma}\label{lem:weighted-count}
Fix a frozen sector and a compatible height word $(W_0,\ldots,W_n)$ with $n\ge1$.
Restrict every domain before taking its weight supremum, with empty
domains contributing zero.  Then
\begin{equation}\label{eq:weighted-count}
 \Xi_n:=\sum_{|\mathfrak h|=n}\sup_{D_{\mathfrak h}}p_{\mathfrak h}
 \le C\frac{V_{n-1}^2W_n}
              {W_0^{1+2\gamma}(\log W_0)^2}\,
              \mathcal E_n(\mathbf W).
\end{equation}
The sum includes every integer history realized by some source in its
domain, rather than only those realized on one fixed surface.
\end{lemma}

\begin{proof}
We first count the possible integer histories and then bound the
weight of each one.  Both bounds are uniform over the fixed root
sector and height word.

A rank-two Euclidean lattice of covolume $D$ with a basis of lengths
at most $B_*$ has at most $CR_*^2/D$ points in a ball of radius
$R_*\ge CB_*$.  Indeed, attach a half-open fundamental parallelogram
to every counted point.  These parallelograms are disjoint, each has
area $D$, and their union lies in a disk of radius $R_*+2B_*\le CR_*$.

For a fixed integer prefix, the two homology lattices
$\mathcal L_{i,j}$ are fixed even though the initial periods vary.
At depth zero their covolumes are one.  Lemma~\ref{lem:homology}
bounds the labels of the loop and its partner by
$CV_0/\sqrt{W_0^{1+\gamma}\log W_0}$ and
$CU_0/\sqrt{W_0^{1+\gamma}\log W_0}$, giving at most
$C(V_0U_0/(W_0^{1+\gamma}\log W_0))^2$ first pairs.
At depth $j\ge1$, the same lemma gives
$D_{i,j}\asymp V_{j-1}W_j/(W_0^{1+\gamma}\log W_0)$,
$|\mathbf v_{1,j}|\le CV_j/\sqrt{W_0^{1+\gamma}\log W_0}$, and
$|\mathbf v_{2,j}|\le CU_j/\sqrt{W_0^{1+\gamma}\log W_0}$.
The preceding child bases have lengths at most
$CW_j/\sqrt{W_0^{1+\gamma}\log W_0}$.
Since $V_j/W_j\to\infty$, the counting radii dominate those basis
lengths. The number of possible next pairs over the union of all
source domains is therefore at most
$CV_j^2U_j^2/(W_0^{2+2\gamma}(\log W_0)^2D_{1,j}D_{2,j})$,
which is bounded by $C(V_jU_j/(V_{j-1}W_j))^2$.
Changing a complement by an integer multiple of its loop changes
neither the child lattice nor the slit; it creates no additional
history.  The twist is fixed.  Multiplying the pair counts and using
$U_j\asymp W_{j+1}$ therefore cancels all intermediate scales:
\begin{equation*}
 \begin{aligned}
 \#\{\text{integer histories of length }n\}
 \le C^n
 \left(\frac{V_0U_0}{W_0^{1+\gamma}\log W_0}
       \prod_{j=1}^{n-1}\frac{V_jU_j}{V_{j-1}W_j}\right)^2
 \le C^n\left(\frac{V_{n-1}W_n}
                         {W_0^{1+\gamma}\log W_0}\right)^2.
 \end{aligned}
\end{equation*}

For the weights, normal ancestors give \eqref{eq:history-weight} on every
restricted domain.  To simplify that product, write $h_j=\log W_j$
and use $\gamma-1=t+r\eps$ to obtain
$-t\sum_{j<n}h_j=-(h_n-h_0)+r\eps\sum_{j<n}h_j+O(n)$.
Since $\sum_{j<n}h_j\le h_n/(\gamma-1)+Cn$, it follows that
$$\prod_{j<n}W_j^{-t}\le (W_0/W_n)
\exp\{r\eps\log W_n/(\gamma-1)+Cn\}.$$
Also $h_j\le C\gamma^jh_0$ and $\delta_j=d_0/(rh_j)$, so
$\log\prod_{j<n}\delta_j^{-2}
\le Cn+2n\log h_0+n(n-1)\log\gamma$,
which is at most $Cn+Cn\log\log W_0+Cn^2$.
Multiply these weight bounds by the history count. Its geometric
factor $(V_{n-1}W_n/(W_0^{1+\gamma}\log W_0))^2$, multiplied by
$W_0/W_n$, equals $V_{n-1}^2W_n/(W_0^{1+2\gamma}(\log W_0)^2)$.
Absorbing $C^n$ into $e^{Cn}$ proves \eqref{eq:weighted-count}.
The suprema may be attained on different initial surfaces; the
containing count is what permits their sum.
\end{proof}
\subsection{Volume-preserving period coordinates}\label{subsec:area-fibers}

Both exceptional events will be estimated by varying the two torus
areas while fixing the current slit, the retained loop and its partner. We first
describe this variation in the actual initial-period coordinates.

Fix an integer history, a frozen root sector, and a compatible height
word of depth $n\geq1$. Abbreviate $V=V_{n-1}$, $W=W_n$, and
$\delta=\delta_{n-1}$, and put
$M=V/\sqrt{W_0^{1+\gamma}\log W_0}$ and
$N=W/\sqrt{W_0^{1+\gamma}\log W_0}$.
The retained loop and its partner from the incoming edge have fixed labels
$\mathbf v_1,\mathbf v_2\in\mathbb Z^4$ and physical lengths comparable
to $V,W$.  For the current slit write $\ell=\ell_n=(\mathbf m,1)$, where $\mathbf m=\mathbf m_n$.
Fix their frozen periods $\bar w_n=Z_*\ell$, $\bar v_1=P_*\mathbf v_1$, and
$\bar v_2=P_*\mathbf v_2$.
The fiber consists of the initial period matrices producing these
three prescribed vectors.  It has real dimension four: six output
coordinates are fixed in the ten-dimensional full period space.
Choose fixed complementary labels $\mathbf u_1,\mathbf u_2$ so that
$(\mathbf v_1,\mathbf u_1)$ and $(\mathbf v_2,\mathbf u_2)$ are oriented
integral bases of the two current torus homology lattices.  With
$J(x_1,x_2)=(-x_2,x_1)$, the frozen periods $\bar u_i=P_*\mathbf u_i$ of the complementary labels satisfy
\begin{equation}\label{eq:fiber-coordinates}
 \bar u_1=\xi \bar v_1+A_1J\bar v_1/|\bar v_1|^2,\qquad
 \bar u_2=\tau \bar v_2+A_2J\bar v_2/|\bar v_2|^2.
\end{equation}
Here $A_i>0$ is the corresponding torus area, and $\xi,\tau$ are
literal real projections, without reduction modulo integers.  Set
$\Sigma=A_1+A_2$ and $s_A=A_1/\Sigma$.  We allow $\Sigma$ in a fixed
compact positive interval and $s_A$ in a compact subinterval of $(0,1)$;
this includes the bounded radial thickening used below.

At fixed $\bar w_n$, the physical slit $w_n=G_*^{-1}\bar w_n$ and the map
$T=G_{w_n}G_*^{-1}$ are fixed.  The normalized child lattices therefore
have bases
\begin{equation}\label{eq:fiber-bases}
 B_1=\frac{[T\bar v_1\ \ T\bar u_1]}{\sqrt{\Sigma s_A}},\qquad
 B_2=\frac{[T\bar v_2\ \ T\bar u_2]}{\sqrt{\Sigma(1-s_A)}}
 \quad\in\operatorname{SL}_2(\mathbb R).
\end{equation}
We integrate in the literal projections and areas after fixing these
outputs. The next lemma gives their volume element and containing
intervals; it also controls the relative slit label, which will bound
the last output $\bar v_2$.

\begin{lemma}\label{lem:residual-fiber}
The plane $E_n=\operatorname{span}(\mathbf v_1,\mathbf v_2)$ spanned
by the labels of the retained loop and its partner
is Lagrangian, meaning that $\omega_{\rm hom}$ vanishes on this
two-plane, and
\begin{equation}\label{eq:relative-residual}
 \begin{aligned}
 \operatorname{dist}(\mathbf m_n,E_n)
 &\le C\lambda_*\sum_{j=0}^{n-2}\frac{\delta_j}{V_j}
 \le \varrho_0,\qquad
 \varrho_0:=C_0\lambda_*\frac{\delta_0}{V_0}.
 \end{aligned}
\end{equation}
The sum is empty for $n=1$, and $C_0$ is independent of the history and its depth.
In the orthogonal decomposition
$\mathbf m=a'\mathbf v_1+b'\mathbf v_2+\mathbf r$, one has
$a',b'=1+o(1)$, in particular $|b'|\geq c$.
Moreover $\varrho_0\leq
CW_0^{-(t-r\eps)/2}/\sqrt{\log W_0}\to0$.

The full-period volume element in these coordinates is
\begin{equation}\label{eq:period-volume}
 \begin{aligned}
 dZ_*&=d\bar w_n\,d\bar v_1\,d\bar v_2\,d\xi\,d\tau\,dA_1\,dA_2\\
     &=\Sigma\,d\bar w_n\,d\bar v_1\,d\bar v_2\,d\xi\,d\tau\,d\Sigma\,ds_A.
 \end{aligned}
\end{equation}
Here $d\bar w_n,d\bar v_1,d\bar v_2$ are planar Lebesgue measures.
For fixed outputs $(\bar w_n,\bar v_1,\bar v_2)$, the bounded source box confines
$\xi,\tau$ to intervals of lengths $CM^{-2},CN^{-2}$ with centers
independent of the areas. Consequently an allowed area set of
volume at most $\kappa_{\rm ar}$ for every fixed $(\xi,\tau)$
has $(\xi,\tau,A_1,A_2)$-coordinate volume at most
$C\kappa_{\rm ar}/(M^2N^2)$.
The same conclusion holds if, for every fixed $(\Sigma,\xi,\tau)$,
the allowed $s_A$ values have length at most $\kappa_{\rm ar}$.
\end{lemma}
\begin{proof}
The retained loop and its partner lie in symplectically orthogonal torus planes,
so $\omega_{\rm hom}(\mathbf v_1,\mathbf v_2)=0$ and their independent
span $E_n$ is Lagrangian.  Put
$\mathbf e_i=\Pi_{E_n^\perp}\mathbf u_i$, where $\Pi$ denotes Euclidean
orthogonal projection.  The matrix $\Omega_{\rm hom}$ defined by
$\omega_{\rm hom}(x,y)=x^{\mathsf T}\Omega_{\rm hom}y$
is orthogonal and maps $E_n$ isometrically onto $E_n^\perp$.
The equations $\omega_{\rm hom}(\mathbf v_1,\mathbf e_1)=1$ and
$\omega_{\rm hom}(\mathbf v_2,\mathbf e_1)=0$, together with
$\omega_{\rm hom}(\mathbf v_1,\mathbf e_2)=0$ and
$\omega_{\rm hom}(\mathbf v_2,\mathbf e_2)=1$, identify
$\mathbf e_1,\mathbf e_2$ as a dual basis in $E_n^\perp$.
The uniformly nondegenerate normalized Gram matrix in
Lemma~\ref{lem:homology} therefore gives
$|\mathbf e_1|\le C/M$ and $|\mathbf e_2|\le C/N$.

Let $v_1',v_2'$ be the next loop and its partner, of lengths $V',U'$,
with frozen periods $\bar v_i'=G_*v_i'$ for $i=1,2$.
If $\mathbf v_1'=\alpha_1\mathbf v_1+\beta_1\mathbf u_1$, then
$\beta_1=\omega_{\rm hom}(\mathbf v_1,\mathbf v_1')
=(\bar v_1\times \bar v_1')/A_1$.
Relative to the current slit, the retained loop and its partner have transverse
components $O(\delta/W)$, and those of the next pair are at most
$C\delta_n/W\le C\delta/W$.  Taking determinants gives
$|\beta_1|\le C\delta V'/W$ and, similarly,
$|\beta_2|\le C\delta U'/W$ for $\mathbf v_2'$.
After dividing by the next label lengths
$V'/\sqrt{W_0^{1+\gamma}\log W_0}$ and
$U'/\sqrt{W_0^{1+\gamma}\log W_0}$, the
off-plane components are bounded by $C\delta/(MN)$ and
$C\delta/N^2$, respectively.
The normalized new labels remain uniformly independent.
Projecting them onto $E_n$ changes them by these small amounts,
so their projections still form a basis with bounded inverse
change-of-basis norm.  Every unit vector of $E_{n+1}$ consequently
has $E_n^\perp$-component $O(\delta/(MN))$, which gives
$\|\Pi_{E_{n+1}}-\Pi_{E_n}\|\le C\delta/(MN)$.
Since $|\mathbf m_n|\le CN$, this plane change increases its
distance to the plane by at most $C\delta/M$.
The update $\mathbf m_{n+1}=\mathbf m_n+\mathbf v_1'+\mathbf v_2'$
adds a vector in $E_{n+1}$ and does not affect that distance.
Since $\mathbf m_1\in E_1$, the transitions from $E_1$ to $E_n$
contribute at most $C\lambda_*\sum_{j=0}^{n-2}\delta_j/V_j$ in total.
For a sufficiently tall root, $W_{j+1}\ge2W_j$ by
Lemma~\ref{lem:height-words}. Hence $\delta_{j+1}\le\delta_j$ and
$V_{j+1}\ge 2^r V_j$, which gives \eqref{eq:relative-residual}.
Substituting $V_0=W_0^r$ and
$\delta_0=d_0/(r\log W_0)$ yields the stated bound tending to zero.
Finally, $\mathbf m=\mathbf v_1+\mathbf v_2+\mathbf m_-$ with
$|\mathbf m_-|=o(M)$.  The uniformly independent normalized
loop labels imply $a',b'=1+o(1)$.

The four labels $(\mathbf v_1,\mathbf u_1,\mathbf v_2,\mathbf u_2)$
form an integral symplectic basis of absolute homology: each pair
is a positive basis of its torus, and the two torus planes are
symplectically orthogonal. Thus changing from the initial absolute
periods to $(\bar v_1,\bar u_1,\bar v_2,\bar u_2)$ preserves Lebesgue volume.
Adding $\bar w_n=P_*\mathbf m+\bar w_0$ preserves volume as well, since its
coefficient of the initial relative period $\bar w_0$ is one. Finally,
for each fixed $\bar v_i\ne0$, the map
$(\xi_i,A_i)\mapsto\xi_i\bar v_i+A_iJ\bar v_i/|\bar v_i|^2$ has determinant
$\bar v_i\times J\bar v_i/|\bar v_i|^2=1$; here $(\xi_1,\xi_2)=(\xi,\tau)$.
The full change of variables is block triangular, so it has
Jacobian one. The substitution $(A_1,A_2)=(\Sigma s_A,\Sigma(1-s_A))$
has absolute Jacobian $\Sigma$, proving \eqref{eq:period-volume}.
These identities allow Fubini's theorem on arbitrary measurable
history domains.

To integrate the area restriction, decompose the fixed complement labels as
$\mathbf u_i=\alpha_i\mathbf v_1+\beta_i\mathbf v_2+\mathbf e_i$.
The source bound $\|P_*\|\le C$ and the bounds on $\mathbf e_i$
give
\begin{align*}
 \left|\xi-
 \frac{(\alpha_1\bar v_1+\beta_1\bar v_2)\cdot \bar v_1}{|\bar v_1|^2}\right|
 &\le C/M^2,\nonumber\\
 \left|\tau-
 \frac{(\alpha_2\bar v_1+\beta_2\bar v_2)\cdot \bar v_2}{|\bar v_2|^2}\right|
 &\le C/N^2.\label{eq:literal-projection-intervals}
\end{align*}
These centers depend only on the fixed outputs and labels.
Enlarge the projections to the displayed intervals and the areas
to a fixed compact positive box. Their projection lengths have
product $O(M^{-2}N^{-2})$. Integrating an allowed area set of
volume $\kappa_{\rm ar}$ therefore gives the stated coordinate-volume
bound. For the $s_A$ formulation, integrate first in $s_A$ and then in
$\Sigma$; the factor $\Sigma$ in \eqref{eq:period-volume} is bounded
on this compact range. No conditional distribution of the area
ratio is assumed.
\end{proof}

\subsection{From area slices to weighted losses}
\label{subsec:area-one-transfer}

The following lemma includes the transfer from full period space to
the area-one root measure, using the overhead
$\mathcal E_n(\mathbf W)$ already defined in
\eqref{eq:history-overhead}.

\begin{lemma}
\label{lem:area-slice-integration}
For each history $\mathfrak h$ in a fixed height word $\mathbf W$,
let $F_{\mathfrak h}\subset D_{\mathfrak h}(\mathbf W)$ be a measurable
event.  Suppose that, on a fixed bounded radial thickening of this
domain, the event has a containing extension whose allowed $s_A$ values
have length at most $\kappa_{\rm ar}$ for every fixed
$(\bar w_n,\bar v_1,\bar v_2,\Sigma,\xi,\tau)$.
Then its original incoming weighted mass satisfies
\begin{equation}\label{eq:area-slice-weighted}
 \int_\Omega\sum_{|\mathfrak h|=n}
 p_{\mathfrak h}(Z)\mathbf1_{F_{\mathfrak h}}(Z)\,d\mu_\Omega(Z)
 \leq C^n\delta_{n-1}^2\kappa_{\rm ar}\,
           \mathcal E_n(\mathbf W).
\end{equation}
The same bound holds if, for every fixed $(\bar w_n,\bar v_1,\bar v_2,\xi,\tau)$,
the containing extension restricts $(A_1,A_2)$ to a measurable set
of two-dimensional Lebesgue measure at most $\kappa_{\rm ar}$.
All domains and weight suprema retain their original normal
ancestors; transition probabilities are not recomputed after radial
dilation.
\end{lemma}
\begin{proof}
We first use Fubini to bound the full-period volume of one history,
then sum with the original weight suprema.

To work in full period space, form for an area-one set $F$ the bounded radial cone
$\widehat F=\{\rho Z:Z\in F,\ 1\le\rho\le1+\kappa_0\}$,
where $\kappa_0>0$ is fixed.
Radial disintegration of period volume, together with
$\mu(\Omega)\asymp W_0^2$, gives
$\mu_\Omega(F)\le CW_0^{-2}\operatorname{vol}(\widehat F)$.
The frozen change of frame has determinant one on each period
coordinate, so it preserves this ten-dimensional volume.
Dilation preserves all integer labels and changes lengths and areas
by bounded factors.  The cylinder argument in
Lemma~\ref{lem:homology} and the coordinate estimates therefore remain
uniform on this cone.
For each original restricted history domain, keep the number
$\sup_{D_{\mathfrak h}}p_{\mathfrak h}$ fixed throughout this
enlargement; no transition weight is recalculated.

For a fixed history, put
$e_0=C(W_0^{(1-\gamma)/2}/\sqrt{\log W_0}+\varrho_0)$.
The relative-label decomposition in
Lemma~\ref{lem:residual-fiber} gives
$\bar w_n-a'\bar v_1-b'\bar v_2=\bar w_0+P_*\mathbf r$, hence
$|\bar w_n-a'\bar v_1-b'\bar v_2|\le e_0$.
As $|b'|\ge c$, fixing $\bar w_n,\bar v_1$ confines $\bar v_2$ to a disk of radius
$Ce_0$. The cross-product bounds for the retained pair also give
$|\bar w_n\times \bar v_2|\le C\delta$.
Since $|\bar w_n|\asymp N$, this is a strip of width $C\delta/N$,
and its intersection with the disk has area at most $Ce_0\delta/N$.
Likewise $\bar v_1$ has longitudinal range $O(M)$ and transverse
range $O(\delta/N)$, hence output area at most $C\delta M/N$.
Lemma~\ref{lem:root-sector} bounds the area of the slit output
$\bar w_n$ by $CN^2$.

Either hypothesis of the lemma gives allowed
$(\xi,\tau,A_1,A_2)$-coordinate volume at most
$C\kappa_{\rm ar}/(M^2N^2)$ by
Lemma~\ref{lem:residual-fiber}. Multiply this by the output areas
and use \eqref{eq:period-volume}. The containing full-period volume
for one history and sector is bounded by
\begin{equation*}
 C\kappa_{\rm ar}N^2\frac{\delta M}{N}
 \frac{e_0\delta}{N}\frac1{M^2N^2}
 =\frac{C\kappa_{\rm ar}\delta^2e_0}{MN^2}.
\end{equation*}

Finally, multiply the preceding bound by
$\sup_{D_{\mathfrak h}}p_{\mathfrak h}$ and sum with
\eqref{eq:weighted-count}, whose geometric factor is
$M^2N^2W_0/W$.  Include the root-density factor
$C/W_0^2$ and at most $CW_0^{1+\gamma}\log W_0$ frozen sectors.
Apart from $C^n\kappa_{\rm ar}\mathcal E_n(\mathbf W)$, the
remaining product is
\begin{equation*}
 \begin{aligned}
 \frac{\delta^2e_0}{MN^2}\cdot M^2N^2\frac{W_0}{W}
 \cdot W_0^{\gamma-1}\log W_0
 =\delta^2\frac{e_0M}{W}W_0^\gamma\log W_0
 =\delta^2\frac{V}{W}e_0W_0^{(\gamma-1)/2}\sqrt{\log W_0}.
 \end{aligned}
\end{equation*}
The factor following $\delta^2$ is uniformly bounded.
Indeed, the first term in the definition of $e_0$ cancels the
root power and logarithm, while \eqref{eq:relative-residual} bounds
$\varrho_0W_0^{(\gamma-1)/2}\sqrt{\log W_0}$ by
$C\delta_0\log W_0\,W_0^{\gamma-r}\le CW_0^{r\eps}$.
For the incoming parent scale $P=W_{n-1}$, one has
$V=P^r$, $W\asymp P^\gamma$ and $P\ge W_0$.
Since $\gamma-r=r\eps$, it follows that
\begin{equation*}
 \begin{aligned}
 \frac{V}{W}e_0W_0^{(\gamma-1)/2}\sqrt{\log W_0}
 \le C P^{r-\gamma}W_0^{r\eps}
 =C(W_0/P)^{r\eps}\le C.
 \end{aligned}
\end{equation*}
This proves \eqref{eq:area-slice-weighted} with the original
incoming weights.
\end{proof}

\section{Averaged estimates for failures of normality}\label{sec:averaged-obstructions}
For each height word, we estimate the incoming mass of
$B_{\mathrm{thin}}$ and $B_{\mathrm{per}}$ in the area coordinates of
Section~\ref{sec:periods}. A short vector restricts one torus area.
Near a periodic orbit, a common shear produces short vectors in both
lattices and hence restrictions on both areas.

\subsection{Short vectors}\label{sec:short-loss}
For a height word $\mathbf W$ and a threshold $\sigma_n>0$, let
$\mathcal L_n(\mathbf W;\sigma_n)$ be the incoming mass of endpoints
satisfying $\min_i\sys(\Lambda_i)<\sigma_n$.
This is measured by $\nu_{n,\mathbf W}$ before testing the endpoint.

\begin{proposition}\label{prop:cusp-loss}
For every compatible height word, $n\geq1$, and $0<\sigma_n\leq1$,
\begin{equation}\label{eq:cusp-loss}
 \mathcal L_n(\mathbf W;\sigma_n)
 \leq C^n\delta_{n-1}^2\sigma_n^2\mathcal E_n(\mathbf W),
\end{equation}
where $\mathcal E_n$ is the history overhead in
\eqref{eq:history-overhead}.
\end{proposition}

\begin{lemma}\label{lem:thin-area-slice}
Fix $0<a_-<a_+<\infty$ and $c_*>0$. There are constants
$H_0,C>0$ such that, whenever $v,u\in\R^2$ satisfy $v\times u=1$,
$H=|v|\ge H_0$ and $|c|\ge c_*$ for $c=(v\cdot u)/H^2$,
the family
$\Lambda_A=A^{-1/2}[\mathbb Zv+\mathbb Z(\xi v+Au)]$ satisfies
\begin{equation*}
 \operatorname{Leb}\{A\in[a_-,a_+]:\sys(\Lambda_A)<\sigma\}
 \le C\sigma^2
 \qquad(\xi\in\mathbb R,\ \sigma>0).
\end{equation*}
The same bound holds with a non-strict short-vector inequality.
\end{lemma}
\begin{proof}
For $\sigma>1$ the assertion is immediate, so assume $0<\sigma\le1$
and choose $H_0>2\sqrt{a_+}$.
After rotation, $v=(H,0)$ and $u=(Hc,H^{-1})$.
A short vector with coefficients $(\alpha,\beta)\in\Z^2\setminus\{0\}$
must satisfy
$0<|\beta|<H\sigma/\sqrt{a_-}$ and
$|\alpha+\beta(\xi+Ac)|<\sigma\sqrt{a_+}/H<1/2$.
For each nonzero $\beta$, at most $C(1+|\beta c|)\le C_{c_*}|\beta c|$
integers $\alpha$ can occur. Each allows an interval of length at most
$2\sigma\sqrt{a_+}/(H|\beta c|)$, so their union has length
$O(\sigma/H)$. There are at most $CH\sigma$ admissible nonzero
$\beta$, giving $C\sigma^2$.
The non-strict version follows by decreasing slightly larger thresholds
to $\sigma$.
\end{proof}

We must verify two facts for the retained loop and its partner:
the normalized length $H$ is large, and the shear slope $c$ stays
away from zero.
Fix a history and its outputs $(\bar w_n,\bar v_1,\bar v_2)$ as in
Section~\ref{sec:periods}. For $i\in\{1,2\}$ the physical loop is $v_i=G_*^{-1}\bar v_i$. Write $L=V_{n-1}$
for $i=1$ and $L=W_n$ for $i=2$, so $|v_i|\asymp L$.
For this calculation use the actual slit length $W=|w_n|$,
uniformly comparable to its height-word representative. Set
$T=G_{w_n}G_*^{-1}$ and define the two fixed vectors
\[
 v=T\bar v_i,\qquad u=\frac{TJ\bar v_i}{|\bar v_i|^2}.
\]
Since $\det T=1$ and $\bar v_i\times J\bar v_i=|\bar v_i|^2$, we have
$v\times u=1$. As $A_i$ varies, the second basis vector before area normalization is
$T\bar u_i=\xi_i v+A_i u$, with $\xi_1=\xi$ and $\xi_2=\tau$, by
\eqref{eq:fiber-coordinates}. This gives the family in Lemma~\ref{lem:thin-area-slice}.

To estimate $H$, resolve physical vectors parallel and perpendicular to $w_n$.
The signed windows on the incoming edge give
$v_{i,\parallel}\asymp L$ and $|v_{i,\perp}|\asymp\delta/W$, where
$\delta=\delta_{n-1}$.
The current normalization divides the parallel component by
$\sqrt{W^{1+\gamma}\log W}$ and multiplies the perpendicular
component by the same factor. Consequently,
$|v_\parallel|\leq CL/\sqrt{W^{1+\gamma}\log W}$ and
$|v_\perp|\asymp\delta W^{(\gamma-1)/2}\sqrt{\log W}$.
Since $L\leq CW$, their ratio satisfies
$\frac{|v_\parallel|}{|v_\perp|}
 \leq C\frac{L}{\delta W^\gamma\log W}
 \leq CW^{1-\gamma}\longrightarrow0$.
The perpendicular component dominates, giving
\begin{equation}\label{eq:area-slice-core-length}
 H=|v|\asymp\delta W^{(\gamma-1)/2}\sqrt{\log W},
 \qquad
 H^2\asymp\frac{W^{\gamma-1}}{\log W}\longrightarrow\infty.
\end{equation}

To estimate $c=(v\cdot u)/H^2$, we first compare $\bar v_i$ with the
frozen slit $\bar w_n$.  The physical perpendicular component of $v_i$ is
$O(\delta/W)$, so
$\bar v_i=(v_{i,\parallel}/W)\bar w_n+
 O\!\left(\delta\sqrt{W_0^{1+\gamma}\log W_0}/W\right)$.
This error is small relative to the main term
$L/\sqrt{W_0^{1+\gamma}\log W_0}$.
Indeed, with $P=W_{n-1}\ge W_0$, one has
$W\asymp P^\gamma$, $L\ge cP^r$ and $\delta\asymp1/\log P$;
hence the relative error is at most
$C W_0^{1+\gamma}\log W_0/(P^{\gamma+r}\log P)
\le C W_0^{1-r}=o(1)$.
Since $|\bar w_n|\asymp W/\sqrt{W_0^{1+\gamma}\log W_0}$ and
$v_{i,\parallel}>0$, it follows that
$|\bar v_i|\asymp L/\sqrt{W_0^{1+\gamma}\log W_0}$ and
$\bar w_n\cdot \bar v_i\asymp WL/(W_0^{1+\gamma}\log W_0)>0$.
The perpendicular component of $u$ can now be computed exactly:
\begin{equation}\label{eq:area-complement-transverse}
 \begin{aligned}
 u_\perp
 &=\frac{W^{(\gamma-1)/2}\sqrt{\log W}}{|\bar v_i|^2}
       \det(w_n,G_*^{-1}J\bar v_i)\\
 &=\frac{W^{(\gamma-1)/2}\sqrt{\log W}\,(\bar w_n\cdot \bar v_i)}{|\bar v_i|^2}
 \asymp\frac{\sqrt{W^{1+\gamma}\log W}}{L}.
 \end{aligned}
\end{equation}
Here we used $\det G_*=1$ and $\det(\bar w_n,J\bar v_i)=\bar w_n\cdot \bar v_i$.
For the parallel component,
$\|G_*^{-1}\|=\sqrt{W_0^{1+\gamma}\log W_0}$ gives
$|u_\parallel|\leq
 \frac{CW_0^{1+\gamma}\log W_0}{L\sqrt{W^{1+\gamma}\log W}}$.
Hence $|v_\parallel u_\parallel|\leq
 \frac{CW_0^{1+\gamma}\log W_0}{W^{1+\gamma}\log W}=O(1)$.
Meanwhile,
$|v_\perp u_\perp|\asymp\delta W^\gamma\log W/L
 \ge cW^{\gamma-1}\longrightarrow\infty$.
Thus the perpendicular product dominates the scalar product
$v\cdot u$. Dividing by $H^2\asymp\delta^2W^{\gamma-1}\log W$ gives
\begin{equation}\label{eq:area-slice-shear}
 |c|\asymp \frac{W}{L\delta}\longrightarrow\infty.
\end{equation}
All comparisons are uniform in the history, its depth, and its legal
root domain once the root cutoff is sufficiently large.  In particular,
both hypotheses of Lemma~\ref{lem:thin-area-slice} hold for the loop and its partner.

\begin{proof}[Proof of Proposition~\ref{prop:cusp-loss}]
We estimate the two possible short-vector events separately.
Fix $(\bar w_n,\bar v_1,\bar v_2)$ and use the literal complementary coordinates
of Section~\ref{sec:periods}.  The first normalized lattice is
\begin{equation}\label{eq:thin-fixed-output-basis}
 \Lambda_1=A_1^{-1/2}
  \bigl(\mathbb Z(T\bar v_1)+
    \mathbb Z(\xi T\bar v_1+A_1TJ\bar v_1/|\bar v_1|^2)\bigr),
\end{equation}
and the second has the same form with $\bar v_2,A_2,\tau$.
The preceding calculation verifies the hypotheses of
Lemma~\ref{lem:thin-area-slice} uniformly for both families.
For every fixed $\xi$, the event $\sys(\Lambda_1)<\sigma_n$
therefore allows an $A_1$-set of length at most $C\sigma_n^2$.
For every fixed $\tau$, the second event allows an $A_2$-set
with the same bound.

Fixing also $\Sigma,\xi,\tau$, we have
$A_1=\Sigma s_A$ and $A_2=\Sigma(1-s_A)$.
Since $\Sigma$ lies in a fixed compact positive interval, either
short-vector event restricts $s_A$ to a set of length at most
$C\sigma_n^2$.  The same is true of their union, after increasing
the constant.

This bound also holds on the containing radial cones required by
Lemma~\ref{lem:area-slice-integration}. For $1\le\rho\le1+\kappa_0$,
put $\kappa_\rho=\rho^{(1+\gamma)/2}\sqrt{\log(\rho W)/\log W}$.
Then $\kappa_\rho\asymp1$, and dilation gives
$\Lambda_i(\rho Z)=\operatorname{diag}(\kappa_\rho^{-1},\kappa_\rho)\Lambda_i(Z)$.
Thus the cone over a $\sigma_n$-thin event is contained in a
$C\sigma_n$-thin event.  The geometric bounds remain uniform, and
Lemma~\ref{lem:thin-area-slice} permits every enlarged threshold.

Apply Lemma~\ref{lem:area-slice-integration} with
$\kappa_{\rm ar}=C\sigma_n^2$.  It integrates the projection ranges and area variables using the
volume-preserving period coordinates, retains the original weights, and gives
exactly \eqref{eq:cusp-loss}.  The only probabilistic quantity here
is the incoming mass: the area estimate itself holds on every fixed
period fiber.
\end{proof}

\subsection{Neighborhoods of periodic orbits}\label{sec:periodic}
Near a periodic orbit, a vector of the first lattice has a nearly
parallel partner in the second. The following lemma gives a lower
bound for the time during which both vectors are short.

\begin{lemma}\label{lem:cusp-occupation}
Let $R,Q\ge1$, $0<\epsilon\le1$, and $0\le\rho\le\rho_*$, where
$\rho_*>0$ is a fixed small constant. Suppose that
$z=(L_1,L_2)$ satisfies $\sys(L_1)\ge\epsilon$ and
$\dist(z,\mathcal O)\le\rho$ for a periodic $H$-orbit with
$\vol(\mathcal O)\le R$. Then an interval $I\subset[0,1]$ of
length at least $c/Q$ satisfies
\begin{equation}\label{eq:cusp-occupation-thresholds}
 \sys((a_{\log Q}u_bz)_i)\le\epsilon_i\quad(b\in I),\qquad
 \epsilon_1=\frac{C}{\epsilon\sqrt Q},\quad
 \epsilon_2=\frac{C\sqrt R(1+Q\rho)}{\epsilon\sqrt Q}.
\end{equation}
\end{lemma}
\begin{proof}
Write $L_i=g_iL_i'$ with $(L_1',L_2')\in\mathcal O$ and $g_i=I+O(\rho)$;
when $\rho=0$, use closedness of $\mathcal O$. The standard commensurator
description gives $L_1'=h\Z^2$ and $L_2'=d^{-1/2}hM\Z^2$, where
$M$ is a primitive integral matrix with $\det M=d>0$. Its stabilizer
index is $d\prod_{p\mid d}(1+1/p)$, so $d\le C\vol(\mathcal O)\le CR$.
Since $d\Z^2\subset M\Z^2$, every $v\in L_1$ has a partner
$v'=\sqrt d\,e\,v\in L_2$, with $e=g_2g_1^{-1}=I+O(\rho)$.

The covering radius of $L_1$ is at most $C_0/\epsilon$. Choose $v\in L_1$
within this distance of $(-K_*/(2\epsilon),K_*/\epsilon)$, for a
fixed sufficiently large $K_*$. Then $|v|\le C/\epsilon$,
$v_y\asymp\epsilon^{-1}$, and $b_*=-v_x/v_y\in[1/4,3/4]$.
On $I=[b_*-c/Q,b_*+c/Q]\subset[0,1]$, one has
$|a_{\log Q}u_bv|\le C/(\epsilon\sqrt Q)$ and
$\|a_{\log Q}u_b\|\le C\sqrt Q$. Consequently,
$|a_{\log Q}u_bv'|\le
\sqrt d\bigl(|a_{\log Q}u_bv|+C\sqrt Q\rho|v|\bigr)
\le C\sqrt R(1+Q\rho)/(\epsilon\sqrt Q)$.
These two nonzero vectors give the claim.

\end{proof}

Fix a compatible height word and use the output coordinates
$(\bar w_n,\bar v_1,\bar v_2)$ and literal projections $(\xi,\tau)$ from
\eqref{eq:fiber-coordinates}--\eqref{eq:fiber-bases}.
Let $J_*$ be a fixed bounded interval containing all
$b_j+[0,1]$, for the finitely many shifts in the normal-input test.

\begin{lemma}\label{lem:simultaneous-cusp-fiber}
Fix the outputs $(\bar w_n,\bar v_1,\bar v_2)$, literal projections $(\xi,\tau)$
and a time $b\in J_*$. In a fixed compact positive area rectangle,
the set on which
$\sys((a_{\log Q}u_bk\Lambda)_i)\le\epsilon_i$ for $i=1,2$
has $(A_1,A_2)$-area at most $C\epsilon_1^2\epsilon_2^2$.
The bound is uniform in the history, outputs, time, projections
and positive thresholds.
\end{lemma}
\begin{proof}
We check that time evolution preserves the nondegenerate area
variation of Subsection~\ref{sec:short-loss}, and then integrate the
two area coordinates.

For the retained loop or its partner, the normalized lattice has a basis
$A^{-1/2}[v,\ \xi v+Au]$, where $u=cv+Jv/H^2$ and $H=|v|$.
Equations \eqref{eq:area-slice-core-length}--\eqref{eq:area-slice-shear}
give $H\to\infty$, $|c|\to\infty$, and
$|v_\parallel|/|v_\perp|\to0$.  Put $F_b=a_{\log Q}u_bk$.
After the quarter-turn, the dominant component of $v$ is horizontal:
$F_b v=\bigl(\sqrt Q(-v_\perp+bv_\parallel),\,
                  v_\parallel/\sqrt Q\bigr)$.
Since $|v_\parallel|/|v_\perp|\to0$, the bounded shear cannot cancel
this component. Uniformly for $b\in J_*$, we have
$H_b:=|F_b v|\asymp\sqrt Q H$ and $|F_b Jv|\le C\sqrt Q H$.
Since $F_b$ has determinant one, the transformed basis has the
same form, with shear coefficient
$c_b=\frac{F_b v\cdot F_b u}{H_b^2}
 =c+\frac{F_b v\cdot F_b Jv}{H^2H_b^2}
 =c+O(H^{-2})$.
Thus $H_b$ is large and $|c_b|$ stays uniformly bounded away from
zero.  Lemma~\ref{lem:thin-area-slice} applies uniformly in time.

Now fix $(\bar w_n,\bar v_1,\bar v_2,b,\xi,\tau)$.
The first lattice depends only on $A_1$, and the second only on
$A_2$.  Their short-vector conditions restrict these two coordinates
to sets of lengths at most $C\epsilon_1^2$ and $C\epsilon_2^2$.
This holds for all positive thresholds and for non-strict
inequalities by Lemma~\ref{lem:thin-area-slice}. At these fixed
coordinates the first condition involves only $A_1$ and the second
only $A_2$, so Fubini gives the product area bound.
The saving uses two free area coordinates in full period space;
it asserts no product estimate on a fixed-total-area slice.
\end{proof}

\begin{proposition}\label{prop:periodic-loss}
Let $\chi=1-\eta(2A+2)>0$, with $A$ as in
Theorem~\ref{thm:LMW}. For every compatible height word and $n\ge1$,
\begin{equation}\label{eq:periodic-loss}
 \begin{aligned}
 L_n^{\rm per}(\mathbf W)
 &\le C^n\delta_{n-1}^2\mathcal E_n(\mathbf W)
          \frac{R^{2A+2}(\log Q)^{2A}}{Q}\\
 &\le C^n\delta_{n-1}^2\mathcal E_n(\mathbf W)
          W_n^{-\chi t}(\log W_n)^{2A}.
 \end{aligned}
\end{equation}
The estimate also holds for the larger set of nodes with
$\sys(\Lambda_1)\ge\sigma(W)$ and some $z_j\in\mathscr B(Q,R)$;
no thickness condition on the second lattice is needed for this
geometric estimate.
\end{proposition}
\begin{proof}
First allow a general tube radius $\rho$ and a lower bound $\theta$
for the first input systole. Lemma~\ref{lem:cusp-occupation}
provides thresholds $\epsilon_1,\epsilon_2$ in
\eqref{eq:cusp-occupation-thresholds} on an interval of length
$c/Q$. For a shifted input this interval lies in $b_j+[0,1]$
in the unshifted time variable. Here $Q,R$ are the height-word
scales; actual scales are uniformly comparable to them.

We check the bounded radial extension required by
Lemma~\ref{lem:area-slice-integration}. Dilate the area-one source
by $s\in[1,1+\kappa_0]$ and put
$\kappa_s=s^{(1+\gamma)/2}
\sqrt{\log(s|w|)/\log|w|}\asymp1$.
The normalized lattice pair changes from $\Lambda$ to
$D_{\kappa_s^2}\Lambda$, where
$D_\lambda=\diag(\lambda^{-1/2},\lambda^{1/2})$. Hence the shifted input changes by
\begin{equation*}
 u_{b_j}kD_{\kappa_s^2}\Lambda
   =h_{s,j}z_j,\qquad
 h_{s,j}=u_{b_j}D_{\kappa_s^2}^{-1}u_{-b_j}\in H.
\end{equation*}
Both $h_{s,j}$ and its inverse are uniformly bounded. Every periodic
$H$-orbit is invariant under this common action, and left
multiplication by $h_{s,j}$ is uniformly Lipschitz for our metric.
Thus the radial input remains in a $C\rho$-tube about the same orbit
and its first systole is at least $c\theta$.
Apply Lemma~\ref{lem:cusp-occupation} anew at that input, with its
actual expansion. This gives the same thresholds up to fixed
factors and an interval in the same $J_*$. No interval from the
area-one point needs to be transported.

For a fixed history let $\widehat F_{\mathfrak h}$ be the radial
cone over its bad event. At fixed outputs put
$Q_{\rm act}=Q(|w_n|)=Q(|G_*^{-1}\bar w_n|)$. Thus the actual expansion is fixed
as the torus areas vary. On the containing full-period domain, the
preceding occupation bound gives
\begin{equation*}
 \mathbf1_{\widehat F_{\mathfrak h}}
 \le CQ\int_{J_*}
 \mathbf1_{\{\sys((a_{\log Q_{\rm act}}u_bk\Lambda)_i)
                     \le C\epsilon_i,\ i=1,2\}}\,db.
\end{equation*}
For each fixed $b$, Lemma~\ref{lem:simultaneous-cusp-fiber} bounds
the allowed $(A_1,A_2)$-area by $C\epsilon_1^2\epsilon_2^2$.
The full-period estimate in the proof of
Lemma~\ref{lem:area-slice-integration} integrates the projections
and outputs, sums the integer histories with their original weight
suprema, and transfers back to area one. Tonelli integrates the
last display over the bounded interval $J_*$. The resulting bound is
\begin{equation*}
 C^n\delta_{n-1}^2 Q\epsilon_1^2\epsilon_2^2\mathcal E_n
 \le C^n\delta_{n-1}^2\mathcal E_n
              \frac{R\theta^{-4}(1+Q\rho)^2}{Q}.
\end{equation*}
The radial extension leaves the original history-weight suprema
unchanged; no transition probability is recomputed.

For $\mathscr B(Q,R)$ the tube radius is
$\rho=R^A(\log Q)^A/Q$, up to fixed factors. It tends to zero
under the parameter choices of Section~\ref{sec:budget}, so the
lemma applies also to its bounded radial enlargement. The first-lattice
thickness and bounded shifts give $\theta\asymp R^{-1/4}$.
Thus $R\theta^{-4}(1+Q\rho)^2
\le CR^{2A+2}(\log Q)^{2A}$ for a large root.
Summing the finite set of shifts proves \eqref{eq:periodic-loss}.
\end{proof}
\section{Summable losses and survival}\label{sec:budget}
Propositions~\ref{prop:cusp-loss} and~\ref{prop:periodic-loss} bound
the two contributions to the loss at each positive depth. We choose
parameters so that their sum over all depths, together with the root
loss, is less than $1/2$. The identity \eqref{eq:first-failure-identity}
then gives positive surviving mass on a positive-measure set of roots.
For a fixed height word write
$D_n=Cn^2+Cn\log\log W_0+Cn$, increasing $C$ when needed.
Recall that $R(W)=W^{\eta t}$, $Q(W)\asymp W^t$ and
$0<\eta<1/[2(2A+2)]$, so
$\chi:=1-\eta(2A+2)>1/2$.

\begin{proposition}
\label{prop:failure-bounds}
For every compatible height word $\mathbf W$ of depth $n\ge1$,
write $R=R(W_n)$ and $Q=Q(W_n)$. Then
\begin{equation}\label{eq:h11-bad-arrival}
 \nu_{n,\mathbf W}(B)
 \le C^n\delta_{n-1}^2\mathcal E_n(\mathbf W)
 \left(R^{-1/2}+\frac{R^{2A+2}(\log Q)^{2A}}{Q}\right).
\end{equation}
\end{proposition}
\begin{proof}
At a thin endpoint, $\min_i\sys(\Lambda_i)<\sigma(|w_n|)
\le CKR(W_n)^{-1/4}$. The last threshold is at most $1$
for a large root.
Proposition~\ref{prop:cusp-loss} therefore bounds its incoming
mass by $C^n\delta_{n-1}^2 R(W_n)^{-1/2}\mathcal E_n$.
Proposition~\ref{prop:periodic-loss} bounds the other failure set
by the second term of \eqref{eq:h11-bad-arrival}. Their disjoint
union is $B$, which proves the proposition. In particular, inserting
$\mathcal E_n=W_n^{r\eps/(\gamma-1)}e^{D_n}$ gives
\begin{align}
 L_n^{\mathrm{thin}}(\mathbf W)
 &\le C^n\delta_{n-1}^2
 W_n^{-\eta t/2+r\eps/(\gamma-1)}e^{D_n},
 \label{eq:thin-failure-loss}\\
 L_n^{\mathrm{per}}(\mathbf W)
 &\le C^n\delta_{n-1}^2
 W_n^{-\chi t+r\eps/(\gamma-1)}(\log W_n)^{2A}e^{D_n}.
 \label{eq:direct-periodic-loss}
\end{align}
The original weights in \eqref{eq:arrival-history} are retained
in both bounds; thus they estimate actual first failures.
\end{proof}

Choose $0<t<1$, $r=1+t$, $\gamma=r(1+\eps)$ and $\eps>0$ so that
the geometric window conditions and
\begin{gather*}
 r\eps<(1-\eta/2)t,\qquad r\eps(L+1)<\eta\kappa t,
\qquad \frac{r\eps}{\gamma-1}<\frac{\eta t}{4}
\end{gather*}
hold. Here $L$ is the Sobolev exponent in
Lemma~\ref{lem:relocation}. The first line ensures the local
branching bound. The second makes the two powers saved in
\eqref{eq:h11-bad-arrival} dominate the history factor
$W_n^{r\eps/(\gamma-1)}$. These requirements are compatible:
if $\eps=t^3$, then $r\eps=O(t^3)$ and
$r\eps/(\gamma-1)=O(t^2)$, whereas the right sides are positive
constant multiples of $t$. Hence they hold for sufficiently small
$t$. In particular, $r\eps<t$ and
\begin{equation}\label{eq:rw-decay-exponents}
\begin{aligned}
 d_{\rm thin}=\frac{\eta t}{2}-\frac{r\eps}{\gamma-1}>0,\qquad
 d_{\rm per}=\chi t-\frac{r\eps}{\gamma-1}>0.
\end{aligned}
\end{equation}
More precisely, $d_{\rm thin}>\eta t/4$ and
$d_{\rm per}>(\chi-\eta/4)t>0$, since $2A+2\ge4$ and $\chi>1/2$.

The extra logarithm does not alter the history estimate
$\mathcal E_n$. The upper height recurrence gives
$\log W_n\le\gamma^n(\log W_0+C_{\rm ht}/(\gamma-1))$, and hence,
at fixed parameters,
\begin{equation*}
 2A\log\log W_n\le Cn+C\log\log W_0+C.
\end{equation*}
This is absorbed by increasing the constant in $D_n$ for $n\ge1$.
Choose $a_t>0$ smaller than both exponents in
\eqref{eq:rw-decay-exponents}. Since $\delta_j\le1$ at a large
root, summing \eqref{eq:h11-bad-arrival} over the at most $C^n$
height words and absorbing fixed factors gives
\begin{equation*}
 \nu_n(B)=L_n^{\mathrm{thin}}+L_n^{\mathrm{per}}
 \le \exp\{-a_t\underline h_n+Cn^2+Cn\log\log W_0+Cn\},
\end{equation*}
where the height recurrence gives
$\underline h_n:=\gamma^n(\log W_0-C_{\rm ht}/(\gamma-1))
\le\log W_n$. For large $W_0$ this lower bound is at least
$\frac12\gamma^n\log W_0$. At fixed parameters,
$\sup_{n\ge1}(n^2+n)/\gamma^n<\infty$ and
$\log\log W_0=o(\log W_0)$. A further increase of $W_0$
therefore absorbs all three positive terms simultaneously for every
$n$, yielding some $b_t>0$ such that
\begin{equation*}
 \nu_n(B)\le\exp(-b_t\gamma^n\log W_0)\qquad(n\ge1).
\end{equation*}
The estimate is summable uniformly in the root cutoff. Indeed,
$\gamma^n\ge1+n(\gamma-1)$ gives
\begin{equation*}
 \sum_{n\ge1}\nu_n(B)
 \le \frac{W_0^{-b_t\gamma}}
                {1-W_0^{-b_t(\gamma-1)}}\longrightarrow0.
\end{equation*}

At the root there is no incoming history. Compactness of the
normalized lattice charts gives a uniform positive lower systole
bound. Thus $B_{\mathrm{thin}}$ is absent for large $W_0$, since
$\sigma(W_0)\to0$.
Write $R_0=R(W_0)$ and $Q_0=Q(W_0)$. Conditional on the root slit
and areas, the lattice density is uniformly bounded relative to
product Haar measure, by the product period charts defining $\Omega$.
Lemma~\ref{lem:cusp-occupation}, with fixed positive thickness,
forces a periodic failure to spend time at least $c/Q_0$ in the
simultaneous event with thresholds
$C Q_0^{-1/2}$ and
$C R_0^{A+1/2}(\log Q_0)^A Q_0^{-1/2}$.
For a unimodular lattice, Haar measure of $\{\sys<\epsilon\}$ is
at most $C\epsilon^2$: integrate the modular fundamental domain
above height comparable to $\epsilon^{-2}$ for small $\epsilon$,
and increase $C$ for larger thresholds. Product Haar invariance
therefore bounds the event at each fixed time by
$C R_0^{2A+1}(\log Q_0)^{2A}Q_0^{-2}$. Integrating over the bounded time
interval and dividing by the guaranteed occupation time gives
\begin{equation*}
 L_0\le C\frac{R_0^{2A+1}(\log Q_0)^{2A}}{Q_0}\longrightarrow0.
\end{equation*}
The finite set of shifted tests changes only the constant, and the
power exponent is negative because $(2A+1)\eta<1$; it dominates
the displayed logarithm.

By Lemma~\ref{lem:height-words}, both component areas remain in
$[a,1-a]$ for the same sufficiently large root cutoff.

\begin{proposition}\label{prop:survival}
For sufficiently large $W_0$, a positive-measure set of roots in
$\Omega$ has positive surviving path mass under the original
branching weights.
\end{proposition}
\begin{proof}
The depth-positive losses and the root loss both tend to zero as
$W_0\to\infty$. Choose the root cutoff so that
\begin{equation*}
 L_0+\sum_{n\ge1}(L_n^{\mathrm{thin}}+L_n^{\mathrm{per}})<\frac12.
\end{equation*}
The first-failure identity gives $\int_\Omega s\,d\mu_\Omega>1/2$.
Since $0\le s\le1$, the set $\{Z:s(Z)>0\}$ has positive measure.
Its surviving paths pass every test, and restriction to those
paths only decreases the original incoming cylinder masses.
These are the mass bounds used in the dimension argument below.
\end{proof}

\section{Nonergodic directions and the dimension bound}
\label{sec:dimension}

Fix a root with positive surviving mass, as supplied by
Proposition~\ref{prop:survival}. At a normal vertex of slit length
$W$, incoming mass is divided equally among at least
\begin{equation}\label{eq:dimension-branching}
 c_0W^t/(\log W)^2
\end{equation}
children. We use this bound before subsequent terminations; surviving
children need not retain a uniform branching bound.

Write $\mathcal T_n$ for the depth-$n$ vertices and $h(S)=\log|w(S)|$.
The length windows give
\begin{equation*}
 |h(S')-\gamma h(S)|\le C_h
 \quad\text{for every selected child $S'$ of $S$.}
\end{equation*}
For a root of height $h_0$, set
$a_*=h_0-C_h/(\gamma-1)$ and $b_*=h_0+C_h/(\gamma-1)$.
Increase the root cutoff so that $a_*>0$.
Along a path, write $h_{j+1}=\gamma h_j+e_j$, with $|e_j|\le C_h$.
Then $h_n=\gamma^nh_0+\sum_{j<n}\gamma^{n-1-j}e_j$, so
$|h_n-\gamma^nh_0|\le C_h(\gamma^n-1)/(\gamma-1)$.
Consequently
\begin{equation}\label{eq:height-envelopes}
 a_*\gamma^n\le h(S)\le b_*\gamma^n,
 \qquad S\in\mathcal T_n.
\end{equation}

\begin{lemma}
\label{lem:dimension-gaps}
For any fixed $\eta_0>0$ and a sufficiently tall root, the closed
intervals $I(S)$ centered at
$[w(S)]$ with radius $\eta_0|w(S)|^{-1-\gamma}$ are nested along
each path. Distinct depth-$n$ intervals, $n\ge1$, have distance at least
\begin{equation}\label{eq:deterministic-gaps}
 g_n=c_g\exp(-2b_*\gamma^n).
\end{equation}
Every infinite path determines a unique limiting direction.
\end{lemma}
\begin{proof}
The intervals are chosen wider than the remaining turn of a path
and narrower than the separation between siblings. Indeed, if
$W=|w(S)|$ and $S'$ is a child, then
$d([w(S')],[w(S)])\le (C/\log W)W^{-1-\gamma}$ and
$\operatorname{rad} I(S')\le C\eta_0W^{-\gamma(1+\gamma)}$.
The sum of these quantities is smaller than
$\eta_0W^{-1-\gamma}=\operatorname{rad} I(S)$ for all sufficiently
large $W$, proving nestedness.

For two siblings, Lemma~\ref{lem:separation} gives center separation
at least $cU^{-2}$, while each child radius is
$O(U^{-1-\gamma})=o(U^{-2})$. Their intervals therefore have distance
at least $c'U^{-2}$. At depth $n$, the parent height is at most
$b_*\gamma^{n-1}$, so $U\le C\exp(b_*\gamma^n)$.
This gives \eqref{eq:deterministic-gaps} after fixing a small $c_g$.
Any two distinct depth-$n$ vertices first diverge at a depth
$j\le n$. Their intervals lie in distinct depth-$j$ sibling
intervals, and hence have distance at least $g_j\ge g_n$.
Finally, the nested intervals are nonempty and their diameters
tend to zero by \eqref{eq:height-envelopes}; their intersection is
one limiting direction.
\end{proof}

Let $\theta$ be the limiting direction of an infinite path $(S_n)$ and
put $w_n=w(S_n)$. By Lemma~\ref{lem:height-words}, the total area
exchanged is finite and both torus areas are at least $a$. If $\theta$
is parallel to some $w_n$, the two tori of $S_n$ are invariant modulo
flat area zero, so $\theta\in\NE(X)$. Otherwise, for a unit vector
$e_\theta$ in direction $\theta$, Lemma~\ref{lem:dimension-gaps} gives
$\theta\in I(S_n)$ and hence
\[
 0<|w_n\times e_\theta|
 \le |w_n|\,d([w_n],\theta)
 \le \eta_0|w_n|^{-\gamma}\longrightarrow0 .
\]
Cheung and Masur's splitting criterion \cite[Theorem~2.1]{CheungMasur}
now gives $\theta\in\NE(X)$.

Let $\beta_Z$ be the surviving path measure of
Lemma~\ref{lem:first-failure}. For a vertex $S$, let $p(S)$ be its
incoming mass and $q(S)=\beta_Z([S])$ its surviving cylinder mass.
Then
\begin{equation*}
 0\le q(S)\le p(S),\qquad
 q(S)=\sum_{S'\text{ child of }S}q(S').
\end{equation*}
The limiting-direction map is continuous: common depth-$n$ prefixes
place both limits in an interval whose diameter tends uniformly to zero.
The finitely branching path boundary is compact, so its image is compact.
Push $\beta_Z$ forward by this map. The resulting
measure $\nu$ has mass $k=s(Z)>0$ and is supported on $\NE(X)$.
The next proof uses the equally divided incoming masses to bound
$q(S)$; the surviving masses themselves need not divide equally.

\begin{proposition}
\label{prop:surviving-frostman}
The limiting direction set of a root with positive surviving mass
has Hausdorff dimension at least
\begin{equation}\label{eq:height-dimension}
 \frac{ta_*}{(\gamma-1)(2\gamma b_*-ta_*)}.
\end{equation}
Consequently the same surface satisfies
\begin{equation}\label{eq:dimension-lower}
 \dim_H\NE(X)\ge
 D(r,\eps)=\frac{t}{(\gamma-1)(2\gamma-t)}.
\end{equation}
\end{proposition}
\begin{proof}
We first bound cylinder masses, then interpolate between adjacent
generations to control balls of every radius.

For a sufficiently tall root, the deterministic integers
$m_n=\lfloor c_0\exp(ta_*\gamma^n)/(b_*\gamma^n)^2\rfloor\ge2$
are lower bounds for the number of candidate children at every
normal depth-$n$ vertex, by \eqref{eq:dimension-branching}
and \eqref{eq:height-envelopes}. Put $M_n=\prod_{j<n}m_j$.
Equal division of incoming mass
therefore gives $p(S)\le M_n^{-1}$ at depth $n$, and restriction
to surviving paths gives $q(S)\le M_n^{-1}$ as well.

For a small radius $z$, choose $n$ so that
$g_{n+1}\le z<g_n$. The gap bound shows that $B(\theta,z)$ meets
at most a fixed number of depth-$n$ intervals. At depth $n+1$,
it meets at most $C(1+z/g_{n+1})\le Cz/g_{n+1}$ intervals.
Using the two cylinder-mass bounds gives
\begin{equation}\label{eq:all-scale-frostman}
 \nu(B(\theta,z))\le
 C\min\left\{M_n^{-1},\frac{z}{M_{n+1}g_{n+1}}\right\}
 \le\frac{Cz^s}{M_n(m_ng_{n+1})^s},\qquad0<s<1.
\end{equation}
The last inequality is $\min\{A,B\}\le A^{1-s}B^s$ together with
$M_{n+1}=M_nm_n$. It is the step that controls radii between the
discrete generation scales.

At this fixed root, the polynomial denominator and the integer
part in $m_n$ give $\log m_n=ta_*\gamma^n+O(n+1)$.
Summing this formula and using
$\log g_{n+1}=-2b_*\gamma^{n+1}+O(1)$ yields
$\log M_n\ge[ta_*/(\gamma-1)]\gamma^n-O(n^2)$ and
$\log(m_ng_{n+1})\ge(ta_*-2\gamma b_*)\gamma^n-O(n)$.
In particular,
\begin{equation}
 \log\!\bigl(M_n(m_ng_{n+1})^s\bigr)
 \ge
 \left[\frac{ta_*}{\gamma-1}
       -s(2\gamma b_*-ta_*)\right]\gamma^n-O(n^2).
\end{equation}
For $s$ below \eqref{eq:height-dimension}, the coefficient in
brackets is positive, so the denominator in
\eqref{eq:all-scale-frostman} tends to infinity.
Adjusting the constant for the finitely many larger scales gives
$\nu(B(\theta,z))\le C_sz^s$. For completeness, if $\{U_j\}$ covers the compact limiting-direction
set at a sufficiently small scale, choose a point of that set in
each nonempty $U_j$. The ball bound and subadditivity give
$0<\nu(\R P^1)\le C_s\sum_j(\operatorname{diam}U_j)^s$,
with zero-diameter sets having zero mass by continuity from above.
Taking the infimum over covers gives positive $s$-dimensional
Hausdorff measure. Letting $s$ increase proves
\eqref{eq:height-dimension}.

To remove the finite-root error, note that at every depth some
vertex has $q(S)>0$, because these masses sum to $k>0$.
At such a vertex, divide the subtree masses by its positive
incoming mass $p(S)$. The subtree then has unit incoming mass
and positive surviving mass $q(S)/p(S)$, and satisfies the same
branching, turning, and height estimates. We may therefore repeat
the dimension argument with this vertex as root.
Its height tends to infinity along a sequence of depths, whereas
$C_h/(\gamma-1)$ is fixed. Consequently its new ratio $a_*/b_*$
tends to one. All resulting directions belong to $\NE(X)$ on
the same surface, and taking the supremum of their dimension
bounds gives \eqref{eq:dimension-lower}.
\end{proof}

\begin{theorem}[Masur's upper bound \cite{Masur1992}]\label{thm:masur-upper-external}
For any compact translation surface of genus at least two, the set
of directions whose foliation is minimal but not uniquely ergodic
has Hausdorff dimension at most $1/2$.
Consequently $\dim_H\NUE(X)\le1/2$.
\end{theorem}

The passage from a positive-measure root family to almost every
surface uses the following external results, stated in the form
needed here.

\begin{theorem}
\label{thm:mv-external}
The stratum $\mathcal H(1,1)$ is connected \cite{KontsevichZorich}.
On its area-one locus, Masur--Veech measure has positive finite
mass and, after normalization, is an $\SL_2(\R)$-invariant Radon
probability measure. The Teichm\"uller geodesic flow is ergodic
\cite{Masur1982,Veech1982,Veech1986}.
In particular every measurable $\SL_2(\R)$-invariant set has measure
zero or one.
\end{theorem}

\begin{proof}[Proof of Theorem~\ref{thm:main}]
Fix an admissible parameter pair. The measurable surviving mass
constructed in Section~\ref{sec:survival} is positive on a
positive-measure family of roots by Proposition~\ref{prop:survival}.
By inner regularity, choose a compact subset of positive measure in
this family. Its image $K$ under the map forgetting the marking and
splitting is compact and has positive Masur--Veech measure by
Lemma~\ref{lem:root-periods}. Proposition~\ref{prop:surviving-frostman}
gives \eqref{eq:dimension-lower} on $K$. For each $g\in\SL_2(\R)$,
the affine map $X\to gX$ preserves area and conjugates the directional
flows up to a constant change of speed in each direction. Thus
$\NE(gX)=g\NE(X)$, and the smooth projective diffeomorphism induced by
$g$ on the compact direction circle is bi-Lipschitz. The same dimension
bound holds on $\SL_2(\R)K$.

Let
$G_j=\{g\in\SL_2(\R):\|g\|,\|g^{-1}\|\le j\}$.
Each $G_jK$ is compact by continuity of the action, and
$\SL_2(\R)K=\bigcup_jG_jK$ is Borel. It is invariant and
contains the positive-measure set $K$, so
Theorem~\ref{thm:mv-external} makes it conull.

Choose a countable admissible sequence $t_j\downarrow0$ and
$0<\eps_j=O(t_j^3)$, and intersect the resulting conull sets.
Since $\gamma_j-1=t_j+o(t_j)$ and $2\gamma_j-t_j\to2$, the
bounds \eqref{eq:dimension-lower} imply
$\dim_H\NE(X)\ge1/2$ on this intersection.
The inclusion $\NE(X)\subseteq\NUE(X)$ and
Theorem~\ref{thm:masur-upper-external} give
$\dim_H\NE(X)=\dim_H\NUE(X)=1/2$.
\end{proof}
\section{Arbitrarily slow divergence in moduli space}\label{sec:slow}

Here $X=(S,\omega)\in\mathcal H_1(1,1)$ and $\pi(X)=[S]\in\mathcal M_2$
is the underlying Riemann surface with the differential and all labels
forgotten. For $g\in\mathrm{SL}_2(\mathbb R)$, the surface $gX$ is
obtained by postcomposing its translation charts with $g$.

On a cyclic torus cover Cheung selects the next slit using primitive
vectors of the covering lattice \cite[Proposition~6.1]{cheungslow}.
Here each splitting supplies two torus lattices. A long wait for a
return gives a large local maximum in the slit profile even within a fixed
determinant band, as \eqref{eq:ray-recurrence} shows.
Lemma~\ref{lem:continuation} gives a set of positive transverse measure
in the space of ordered pairs of splittings. From each pair in this set
an infinite branch can follow any prescribed sequence of stays and
advances with bounded shear at each level.
The rate determines when to advance in
Proposition~\ref{prop:prescribed-slits}.

\subsection{Keeping one slit and finding the next}
Label the zeros $P_1,P_2$ and orient the two saddle connections of a
splitting from $P_1$ to $P_2$. Their common holonomy is its slit
vector. Write $(S_1,S_2)$ for an ordered pair of splittings of $X$.
We identify $(S_1,S_2)$ on $X$ with $(gS_1,gS_2)$ on $gX$ for
$g\in\mathrm{SL}_2(\mathbb R)$. Retaining $S_1$ means keeping its
slit and replacing $S_2$ by a new splitting $S'$, so the new pair is
$(S_1,S')$. Retaining $S_2$ instead gives $(S',S_2)$.
Within either splitting we number its two
complementary tori locally. Given transverse slits $w,w'$ on the
original surface, let $\delta=w\times w'=\det(w,w')$ be their signed determinant. The matrix $g$ with
columns $w,w'/\delta$ has determinant one. Applying $g^{-1}$ gives the
\emph{normalized representative with $w$ retained}, in which
$w=e_1=(1,0)$ and $w'=(0,\delta)$. Applying $g$ recovers the original pair.

At step $n$ we retain the splitting $S_n$ and choose just one new
splitting, $S_{n+1}$. We record $S_{n-1}$ as well because every shear
$u_b(x,y)=(x+by,y)$ fixes the current slit $w=w_n=e_1$. Requiring
the preceding slit $w_{n-1}$ to be vertical fixes the origin $b=0$
of shear time. We then forget $S_{n-1}$ and shear both torus lattices
of $S_n$. A candidate for $w_{n+1}$ with coordinates $(x,y)$,
where $y=w\times w_{n+1}\ne0$, becomes vertical at $b=-x/y$. This is its
signed return time measured from the crossing of $w_{n-1}$. For the
returns in Proposition~\ref{prop:prescribed-slits}, the corresponding
peak $M_n$ of the piecewise linear function $\Lambda$ in
Proposition~\ref{prop:slit-profile} satisfies $M_n=\log|b|+O(1)$.

The shear \emph{hits} a given set of
ordered pairs at this time if replacing the other splitting on the
sheared surface by the one with this vertical slit gives a pair in the set.
Undoing the shear by $u_{-b}$ and applying $g$
gives the successor on the original surface. In the next step we
retain this new slit.

Fix $0<a<1/4$ and $0<\Delta_1<a/10$, and put $I=(a,1-a)$.
For each integer $j\ge1$, set $\Delta_j=2^{1-j}\Delta_1$. The
subscript $j$ in $\Sigma_j$ specifies the band $(\Delta_j,2\Delta_j)$
for the absolute determinant of the two slits. The first two
bands are $(\Delta_1,2\Delta_1)$ and $(\Delta_1/2,\Delta_1)$.
Their common endpoint is excluded, as are all band endpoints.

Define $\Sigma_j$ to consist of the following ordered pairs $(S_1,S_2)$
and their reversals $(S_2,S_1)$. In normalized coordinates take
$w=e_1$, $w'=(0,\delta)$ with $\Delta_j<\delta<2\Delta_j$.
Choose real parameters $\lambda,\lambda'\in(1/3,2/3)$ for the first core vector
by prescribing $w\times v_1=\lambda\delta$ and $w'\times v_1=\lambda'\delta$.
Since $v_1+v_2=w'-w$, the two core vectors are
\[
 v_1=(-\lambda',\lambda\delta),\qquad
 v_2=(\lambda'-1,(1-\lambda)\delta).
\]
Set $A_1=A$, $A_2=1-A$ for the areas of these tori and require both
$A$ and $A_1^+=A+\delta(\lambda'-\lambda)$ to lie in $I$. Write $L_i=\mathbb Z v_i+\mathbb Z u_i$ with
$u_i=\xi_i v_i+A_iJv_i/|v_i|^2$, where $\xi_i\in\mathbb R/\mathbb Z$
and $J$ is counterclockwise rotation through $\pi/2$. Changing the
lift of $\xi_i$ adds an integral multiple of $v_i$ to $u_i$ and gives
the same lattice. Take $S_1=(L_1,L_2,w)$ and let $S_2$ be the splitting
given by the twist \eqref{eq:twists} with slit $w'=w+v_1+v_2$.

Along a branch write $j_n$ for the level of the pair $(S_{n-1},S_n)$
at step $n$. Thus $(S_{n-1},S_n)\in\Sigma_{j_n}$, where $j_n$ is the
unique integer satisfying $\Delta_{j_n}<|w_{n-1}\times w_n|<2\Delta_{j_n}$.
At the next step a stay gives $j_{n+1}=j_n$ and an advance gives
$j_{n+1}=j_n+1$.

\begin{lemma}\label{lem:section}
For every $j\ge1$, each pair in $\Sigma_j$ consists of two splittings
of the same surface with all component areas in $I$. With either
slit retained, the normalized pairs in $\Sigma_j$ give a transverse section in
the space with one retained splitting, up to null sets. The natural
transverse measure is finite and has positive smooth density on the
section charts. For Lebesgue-almost every $A\in I$, the section has
positive transverse measure in the fiber with torus areas $(A,1-A)$.
\end{lemma}
\begin{proof}
In the positive chart,
\[
 (w\times v_1,w\times v_2)=\delta(\lambda,1-\lambda),\qquad
 (w'\times v_1,w'\times v_2)=\delta(\lambda',1-\lambda').
\]
All four entries lie in $(0,a)$. A self-intersection of the slit in the
$i$th torus would give $tw\in L_i$ for some $0<|t|\le1$, and hence a
nonzero determinant $tw\times v_i\in A_i\mathbb Z$ of magnitude less
than $A_i$. Thus $w$ embeds in each torus.
The $v_i$ are primitive by construction, and $w,w'$ lie on the same
side of each $\mathbb R v_i$. The twist criterion
\cite[Lemma~3.1]{CheungMasur} therefore gives the second splitting on
the same surface.
By \eqref{eq:twists} its first area is
$A-v_1\times v_2=A+\delta(\lambda'-\lambda)$, so both areas lie in $I$.
To retain $w'$, apply
\[
 H_\delta=\begin{pmatrix}0&1/\delta\\-\delta&0\end{pmatrix}.
\]
Then $H_\delta w'=e_1$, $H_\delta w=(0,-\delta)$, and the new core vectors are
$H_\delta v_1=(\lambda,\delta\lambda')$ and
$H_\delta v_2=(1-\lambda,\delta(1-\lambda'))$. Thus the change from the positive
chart to the reversed chart sends
\[
 (\delta,\lambda,\lambda',A)
 \longmapsto (-\delta,\lambda',\lambda,A+\delta(\lambda'-\lambda)).
\]
By \eqref{eq:twists} the new period basis of the $i$th torus is
$(H_\delta v_i,H_\delta(u_i-v_{3-i}))$. Its longitudinal coordinate is
\[
 \xi_i^*
 =\frac{H_\delta(u_i-v_{3-i})\cdot H_\delta v_i}{|H_\delta v_i|^2}
 =\xi_i+
   \frac{H_\delta(A_iJv_i/|v_i|^2-v_{3-i})\cdot H_\delta v_i}{|H_\delta v_i|^2}
   \pmod{1}.
\]
The added term depends smoothly only on $(\delta,\lambda,\lambda',A)$.
The first four coordinates have absolute Jacobian one, and the last
two are translations on $(\mathbb R/\mathbb Z)^2$. The full change of
coordinates therefore has absolute Jacobian one.

A hit occurs when the companion slit is vertical. Since
$u_b(0,\delta)=(b\delta,\delta)$, its horizontal coordinate crosses
zero at speed $\delta\ne0$. Write $v_i=(s_i,t_i)$. The companion is
$e_1+(v_1+v_2)$ for $\delta>0$ and $e_1-(v_1+v_2)$ for $\delta<0$,
so its horizontal coordinate replaces $s_2$ with absolute Jacobian one.

Use Lebesgue measure in period coordinates \cite[\S2.2]{EskinMasurZorich}
in the form \eqref{eq:period-volume}, fixing $w=e_1$ and total area one.
At a hit $|s_1|=\lambda'$ and $(t_1,t_2)=|\delta|(\lambda,1-\lambda)$.
The latter change of variables has absolute Jacobian $|\delta|$.
The horizontal speed contributes a second factor $|\delta|$. Thus the
volume element is $db\,d\sigma$ with
\[
 d\sigma=C|\delta|^2\,d\delta\,d\lambda\,d\lambda'\,d\xi_1\,d\xi_2\,dA.
\]
Restoring the physical slit contributes $\mathrm d^2w$ in the
determinant-one frame. The density is smooth and positive, with total
mass $O(\Delta_j^3)$. For each fixed $A\in I$, the area condition holds
on an open neighborhood of $\lambda=\lambda'=1/2$, giving positive
measure in that fiber.

For the unit-time flow box in Lemma~\ref{lem:returns}, suppose there
are hits at $0$ and $b$ with $|b|\le1$. Put $h=4\Delta_1/3$. At every
hit $|s_i|<2/3$ and $0<t_i<h$. Pulling the second pair of cores back by
$u_{-b}$ puts both candidates in the same retained lattice with
$|s_i|<2/3+h<1$ and $0<t_i<h$. Their determinant is a multiple of $A_i$
of absolute value less than $2h<a<A_i$, so it vanishes. Primitivity and
$t_i>0$ force the candidates to coincide. The sum of their horizontal
coordinates equals $1$ or $-1$ at each hit. Its change $b(t_1+t_2)$ has
magnitude less than $2$, hence is zero. This gives $b=0$, and the common
sum determines the sign of the twist and thus the companion splitting.
\end{proof}

On $\Sigma_j$ let $\mu_j$ be the transverse measure with $S_1$
retained, normalized to mass one. The change of charts in
Lemma~\ref{lem:section} preserves $|\delta|$ and has absolute Jacobian
one. Hence the transverse measures for the two choices of retained
splitting have the same null sets.

\begin{lemma}\label{lem:returns}
Retain either slit. From $\mu_j$-almost every point of $\Sigma_j$ the shear
hits both $\Sigma_j$ and $\Sigma_{j+1}$ at arbitrarily large positive and negative
times. For either section $\Sigma_j$ or $\Sigma_j\cup \Sigma_{j+1}$, the map taking
a point to its first hit at strictly positive time is invertible and
aperiodic modulo null sets and preserves the natural transverse measure
for the retained splitting.
\end{lemma}
\begin{proof}
Fix the retained slit $w=e_1$ and the areas $(A,1-A)$ of its two numbered
tori. With the slit based at the origin, each normalized lattice
$A_i^{-1/2}L_i$ belongs to
$X=\mathrm{SL}_2(\mathbb R)/\mathrm{SL}_2(\mathbb Z)$, and the pair belongs
to $X^2$. Let $m$ be Haar probability on $X$ and $m_A=m\otimes m$.
The horocycle flow on $(X,m)$ is mixing
\cite[Theorem~2 and Corollary~2]{ratner87}, so its time-one map $u_1$ is
weakly mixing. By the product characterization of weak mixing
\cite[Theorem~2.36]{EinsiedlerWard}, the time-one map of
$\Phi_b(y_1,y_2)=(u_by_1,u_by_2)$ is ergodic on $(X^2,m_A)$.

In this fiber let $S$ be the union of the sections at levels $j$ and $j+1$,
and let $\sigma_A$ be the transverse measure induced by $m_A$ on $S$.
In a marked period chart on the space of unimodular lattices, Haar measure has
density $c\,d^2(A_i^{-1/2}v_i)\,d\xi_i
=c A_i^{-1}d^2v_i\,d\xi_i$ at fixed $A_i$, by \eqref{eq:period-volume}
applied at covolume one. Comparing the two lattice factors with the
volume element in Lemma~\ref{lem:section} gives
\[
 d\sigma=C A(1-A)\,dA\,d\sigma_A.
\]
For Borel $E\subset S$ the unit separation in Lemma~\ref{lem:section}
gives an injective flow box and hence
\[
 V_E=\{\Phi_{-s}y:y\in E,\ 0\le s<1\},\qquad m_A(V_E)=\sigma_A(E).
\]
For almost every $A$, both bands have positive $\sigma_A$-measure.
By the ergodic theorem for $\Phi_1$ and $\Phi_{-1}$, almost every orbit
visits both boxes at arbitrarily large positive and negative integer
times. A visit at time $k$ to $V_E$ gives a hit of $E$ in $[k,k+1)$.
The set $B$ of orbits failing the two-sided hitting conclusion, together
with the orbits having a horizontal period in either lattice, is thus
invariant and $m_A$-null. Since $V_{B\cap S}\subset B$, the box formula
gives $\sigma_A(B\cap S)=0$. Disintegration over $A$ and equivalence of
the two transverse measure classes give the assertion for $\mu_j$.

Off $B$, the hits of either chosen section are discrete and unbounded
in both directions. The return time is the least
positive candidate time $-x/y$ for a companion vector $(x,y)$ satisfying
the Borel section conditions. The integer core labels range over a countable
set, so this time is measurable.
The previous hit inverts the first return. The Ambrose--Kakutani
cross-section theorem \cite[Theorem~4.4(i)]{ShapiraWeiss} gives an
invariant return measure. Its short-box formula identifies it with
$\sigma_A$: apply the formula to a box of time length $1/2$. Integrating
over $A$ gives preservation for the natural transverse measure of the
retained splitting.
Finally, a periodic return would fix the retained lattices after a
nonzero shear $u_b$ (after doubling the period if the tori are
interchanged). For a vector $(s,t)$ in such a lattice with $t\ne0$,
the difference $u_b(s,t)-(s,t)=(bt,0)$ would be a nonzero horizontal
period. This proves aperiodicity.
\end{proof}

\subsection{A criterion for a sequence of splitting slits}\label{subsec:slit-profile}
Represent a direction $\theta\in\mathbb{RP}^1$ by an angle modulo $\pi$.
Write $R_\alpha$ for counterclockwise rotation through $\alpha$,
$e_\theta=(\cos\theta,\sin\theta)$ for a unit representative, and
$e_\theta^\perp=Je_\theta$. Using the diagonal matrices $a_t$ of
Section~\ref{sec:analytic}, write
\[
 g_t^\theta=R_\theta a_{-t}R_{-\theta},\qquad
 a_{-t}=\diag(e^{-t/2},e^{t/2}).
\]
Thus $g_t^\theta$ contracts $e_\theta$ by $e^{-t/2}$ and depends only
on the line $\theta$. In our Teichm\"uller metric the unit-speed
parameter is $s=t/2$. Set
\[
 X_s^\theta=\pi(g_{2s}^\theta X),\qquad
 d_{X,\theta}(s)=d_{\mathcal M_2}\bigl(\pi(X),X_s^\theta\bigr).
\]
At the times when
consecutive slits are short together, their two
retained cylinders determine the distance up to a bounded error.

\begin{lemma}\label{lem:balanced-pair}
Let $S_1,S_2$ be two splittings of a fixed surface
$X\in\mathcal H_1(1,1)$.
Retain either splitting, and write $w$ for its slit on $X$
and $w'$ for the other. Set
\[
  \delta=w\times w',\qquad d=|\delta|,\qquad
  g=\bigl[w,\;w'/\delta\bigr]\in\mathrm{SL}_2(\mathbb R),
  \qquad Y=g^{-1}X.
\] 
Suppose that the normalized pair on $Y$ belongs to $\Sigma_j$
for some $j\ge1$. Then, with
$a_{\log d}=\operatorname{diag}(\sqrt d,1/\sqrt d)$,
\[
  d_{\mathcal M_2}\bigl(\pi(X),\pi(a_{\log d}Y)\bigr)
  =\tfrac12\log(1/d)+O_X(1).
\]
\end{lemma}
\begin{proof}
The surface $Y$ has a splitting $(L_1,L_2,e_1)$ by definition.
Write $v_i=(s_i,t_i)\in L_i$. After applying $a_{\log d}$
and multiplying lengths by $1/\sqrt d$, the retained slit is $e_1$
and the core vectors become
\[
 \widetilde v_i=d^{-1/2}a_{\log d}v_i=(s_i,t_i/d).
\]
In either chart of Lemma~\ref{lem:section}, both $|s_i|$ and $t_i/d$
lie in $(1/3,2/3)$.
The homothety preserves the conformal structure and multiplies areas by
$1/d$. By the slit-torus decomposition \cite[\S3, Fig.~1]{CheungMasur},
the rescaled $i$th torus consists of a parallelogram with sides
$e_1,\widetilde v_i$ and a cylinder of circumference $c_i=|\widetilde v_i|$.
The parallelogram has area $t_i/d$, so the cylinder has height
$H_i=(A_i-t_i)/(dc_i)$.
In particular,
\[
 2/9\le c_i^2\le8/9,\qquad
 a-4\Delta_1/3\le A_i-t_i\le1,\qquad
 1/3\le e_1\times \widetilde v_i\le2/3.
\]

We first show the upper bound.
Replace each cylinder by one of height $dH_i$, with the same boundary
identifications. In orthonormal cylinder coordinates the map is
$(s,y)\mapsto(s,dy)$, and it is the identity on the two parallelograms.
These maps agree along the seams and have maximal dilatation $1/d$.
To bound the distance of the compressed surfaces to $\pi(X)$, cut each cylinder along a
segment joining its boundary vertices whose longitudinal displacement
lies in $[-c_i/2,c_i/2]$. The resulting parallelogram has side $\widetilde v_i$,
bounded second side and area $c_i dH_i=A_i-t_i$. Thus all four
parallelograms have bounded sides and area bounded away from zero.
Fix a reference gluing for each of the finitely many edge identifications.
Map each reference parallelogram affinely to its counterpart, matching
vertices. The maps agree on glued edges. The two side vectors of each
parallelogram form a matrix with bounded entries and determinant
bounded away from zero, giving a uniform dilatation bound. The triangle inequality now
gives $d_{\mathcal M_2}(\pi(X),\pi(a_{\log d}Y))\le\tfrac12\log(1/d)+O_X(1)$.

Next we prove the lower bound.
Fix a smooth area-one conformal metric $h_X$ on $\pi(X)$, and let
$\operatorname{sys}(h_X)$ be the length of its shortest essential closed curve. For any
essential annulus $U$ on a surface $Z$, every $K$-quasiconformal map
$f\colon\pi(X)\to Z$ satisfies
\[
 \operatorname{Mod}(U)\le K\operatorname{Mod}(f^{-1}U)
 \le K/\operatorname{sys}(h_X)^2 .
\]
The first inequality is quasiconformal distortion of annulus modulus
\cite[Ch.~I, \S D and Ch.~II, \S A]{AhlforsQC}. For the second,
every core curve of $f^{-1}U$ has $h_X$-length at least
$\operatorname{sys}(h_X)$, and the extremal length of this family
in $f^{-1}U$ is $1/\operatorname{Mod}(f^{-1}U)$. Each retained cylinder has essential
core in its torus summand and modulus $H_i/c_i=(A_i-t_i)/(dc_i^2)\gg1/d$. Taking the infimum of
$\tfrac12\log K$ over all markings gives the lower estimate.
\end{proof}

\begin{proposition}\label{prop:slit-profile}
Let $S_0,S_1,\ldots$ be splittings of one area-one surface $X$, with
slits $w_0,w_1,\ldots$. Assume $(S_{n-1},S_n)\in\bigcup_j\Sigma_j$
for every $n\ge1$.
Write $W_n=|w_n|$ for $n\ge0$ in the original coordinates on $X$ and
$d_n=|w_{n-1}\times w_n|$ for $n\ge1$. Assume $W_0\le W_1$,
$W_1\ge1$, and $W_{n+1}\ge4W_n$, $d_{n+1}\le2d_n$ for $n\ge1$.
For $n\ge1$ define
\begin{align}\label{eq:slit-peaks}
 t_n=\log\frac{W_n^2}{d_n},\qquad
 m_n=\log\frac{1}{d_n},\qquad
 T_n=\log\frac{W_nW_{n+1}}{d_{n+1}},\qquad
 M_n=\log\frac{W_{n+1}}{W_nd_{n+1}}.
\end{align}
The slit directions converge to a line $\theta$. Let $\Lambda$ be the
piecewise linear function joining $(t_n,m_n)$, $(T_n,M_n)$ and
$(t_{n+1},m_{n+1})$ in that order for each $n\ge1$. Its peaks are
$(T_n,M_n)$, and $\Lambda(t)=M_n-|t-T_n|$ on $[t_n,t_{n+1}]$.
For a constant $C_X$ independent of the sequence and all
$t\in[t_n,t_{n+1}]$,
\begin{align}
 |d_{X,\theta}(t_n/2)-m_n/2|&\le C_X,\label{eq:slit-endpoints}\\
 d_{X,\theta}(t/2)&\le C_X+\tfrac12\Lambda(t),\label{eq:slit-roof}\\
 |g_t^\theta w_n|&\ll\max\{\sqrt{d_n},\sqrt{d_{n+1}}\}.\label{eq:ray-escape}
\end{align}
In particular $m_n\to\infty$ implies $d_{X,\theta}(s)\to\infty$.
\end{proposition}

\begin{proof}
Let $\alpha_n\in[0,\pi/2]$ be the angle between the lines of $w_n$
and $w_{n+1}$. Then $\sin\alpha_n=d_{n+1}/(W_nW_{n+1})$ and
\[
 \frac{\sin\alpha_{n+1}}{\sin\alpha_n}
 =\frac{d_{n+2}}{d_{n+1}}\frac{W_n}{W_{n+2}}\le\tfrac18.
\]
Since $\alpha\le(\pi/2)\sin\alpha$ on this interval, the lines converge
to a line $\theta$ and $\sum_{j\ge n}\alpha_j\le(4\pi/7)\sin\alpha_n$.
In particular, with $\theta_n=\arg w_n$,
\begin{equation}\label{eq:ray-angle}
 |\sin(\theta_n-\theta)|\le\tfrac{4\pi}{7}\frac{d_{n+1}}{W_nW_{n+1}},
 \qquad |w_n\cdot e_\theta^\perp|\le\tfrac{4\pi}{7}\frac{d_{n+1}}{W_{n+1}}.
\end{equation}
By \eqref{eq:slit-peaks},
$T_n-t_n=M_n-m_n=\log(W_{n+1}d_n/(W_nd_{n+1}))\ge\log 2$ and
$t_{n+1}-T_n=M_n-m_{n+1}=\log(W_{n+1}/W_n)\ge\log4$.
Thus $t_n\to\infty$ and the interpolating segments have slopes $1,-1$,
as claimed. For $t_n\le t\le t_{n+1}$, \eqref{eq:ray-angle} gives
\[
 |g_t^\theta w_n|
 \le e^{-t_n/2}W_n+\tfrac{4\pi}{7}e^{t_{n+1}/2}d_{n+1}/W_{n+1}
 =\sqrt{d_n}+\tfrac{4\pi}{7}\sqrt{d_{n+1}} .
\]

At time $t_n$ take $F_n=a_{-2\log W_n}R_{-\theta_n}$.
Then $F_nw_n=e_1$ and $F_nw_{n-1}=(x,\delta)$ with
$|x|\le W_{n-1}/W_n\le1$ and $|\delta|=d_n$. For the normalized
pair $Y=u_{-x/\delta}F_nX$ we have
\[
 a_{\log d_n}Y=u_{-d_nx/\delta}\,a_{-t_n}R_{-\theta_n}X .
\]
This shear has parameter of absolute value at most one. Up to a final
rotation, changing the direction from $\theta_n$ to $\theta$ amounts to
left multiplication by $a_{-t_n}R_{\theta_n-\theta}a_{t_n}$. Its off-diagonal
entries have absolute values $e^{\pm t_n}|\sin(\theta_n-\theta)|$, both
bounded since $t_n>0$ and
\[
 e^{t_n}|\sin(\theta_n-\theta)|
 \le\tfrac{4\pi}{7}\frac{d_{n+1}W_n}{d_nW_{n+1}}\le\tfrac{2\pi}{7}.
\]
Both comparison matrices therefore have uniformly bounded dilatation.
Rotations preserve the conformal structure, so Lemma~\ref{lem:balanced-pair}
and the triangle inequality give \eqref{eq:slit-endpoints}. The projection
of the unit-speed geodesic to moduli space is $1$-Lipschitz. Applying
this at both endpoints bounds $d_{X,\theta}(t/2)$ by
$C_X+\tfrac12\min\{m_n+t-t_n,m_{n+1}+t_{n+1}-t\}$, which is
\eqref{eq:slit-roof}.

The two saddle connections of $S_n$ form a simple closed curve separating
two one-holed tori. At time $t$ its flat length is $2|g_t^\theta w_n|$.
If $m_n\to\infty$, \eqref{eq:ray-escape} makes this length tend to zero
uniformly on $[t_n,t_{n+1}]$.

On any compact $K\subset\mathcal M_2$, choose a thick--thin cutoff below
both the Margulis constant and the minimum hyperbolic systole on $K$.
Each surface in $K$ is then one thick component. For an area-one
translation surface $(X',\omega')$ over $K$, apply Rafi's area bound
\cite[\S3.1 and Theorem~4(2)]{RafiThickThin} to the quadratic
differential $(\omega')^2$. It gives $1\le C_K\ell^2$, where $\ell$ is the
shortest flat length of an essential simple closed curve. The separating curves
above show that the ray eventually leaves $K$. Every bounded ball about
$\pi(X)$ lies in the projection of a compact Teichm\"uller ball:
for radius $D$, take the ball of radius $D+1$ about a marked lift of $X$.
Its compactness follows from the Teichm\"uller parametrization by unit
quadratic differentials at $X$ and times in $[0,D+1]$. Hence
$d_{X,\theta}(t/2)\to\infty$.
\end{proof}

\subsection{Bounded returns with one slit retained}\label{subsec:signed-returns}

Set $B_j^-=20/\Delta_{j+1}$. Starting in $\Sigma_j$, a \emph{stay} is a
hit in $\Sigma_j$ and an \emph{advance} is a hit in $\Sigma_{j+1}$.
After a hit retaining $S_i$, the next step retains the new splitting
that replaced $S_{3-i}$. Work on a common conull domain for the return
iterates and their inverses for both choices of retained splitting.
For $i\in\{1,2\}$, two points in $\Sigma_j$ are \textit{joined} for index $i$
if one is a return of the other retaining $S_i$ with the return time $B_j^-\le |b|\le B$, for the
upper bound $B$ under consideration. This relation is symmetric.

\begin{lemma}\label{lem:signed-packing}
Given $\eta>0$, one can take $B$ so large that, for each $i\in\{1,2\}$,
every measurable $A\subset \Sigma_j$ with no two distinct points
joined for index $i$ has $\mu_j(A)<\eta$.
\end{lemma}
\begin{proof}
Fix $i$. Let $T$ be its return map on $\Sigma_j$ and $\sigma$ its
invariant transverse probability. By Lemma~\ref{lem:section},
$\mu_j\ll\sigma$. Choose $\gamma>0$ such that
$\sigma(A)<\gamma$ implies $\mu_j(A)<\eta$.
Write $b_p(x)$ for the time of the $p$th positive return. By
Lemma~\ref{lem:section}, $b_p(x)\ge p$. Take $r=\lceil B_j^-\rceil$
and choose $m$ with $(m+1)^{-1}<\gamma/2$. Since $b_{mr}$ is finite
almost everywhere by Lemma~\ref{lem:returns}, some $B\ge B_j^-$ gives
$\sigma(G^c)<\gamma/2$ for $G=\{b_{mr}\le B\}$.

The sets $T^{pr}(A\cap G)$, $0\le p\le m$, are pairwise disjoint
on the common conull domain. Indeed, $T^{pr}x=T^{qr}y$ with
$0\le p<q\le m$ would give $x=T^{(q-p)r}y\ne y$ by aperiodicity.
The elapsed time lies between $b_r(y)\ge B_j^-$ and $b_{mr}(y)\le B$,
so $x,y\in A$ would be joined. Invariance gives
$\sigma(A) 
=\sigma(A\cap G)+\sigma(A\cap G^c)
\le(m+1)^{-1}+\sigma(G^c)<\gamma$. Take the larger $B$
for the two choices of $i$.
\end{proof}

\begin{lemma}\label{lem:bridges}
For $x=(S_1,S_2)\in\Sigma_j$, retain $S_i$ and let $b_{j,i}(x)$ be the
first time $b\ge B_j^-$ at which the shear hits $\Sigma_{j+1}$. Write
$\beta_{j,i}(x)$ for the resulting ordered pair. This map is defined almost everywhere
and pulls $\mu_{j+1}$-null sets back to $\mu_j$-null sets.
\end{lemma}
\begin{proof}
Let $T$ be the first return retaining $S_i$ on $\Sigma_j\cup\Sigma_{j+1}$,
and let $b_p(x)$ be the time of its $p$th positive return. By
Lemma~\ref{lem:returns}, almost every $x\in\Sigma_j$ has a finite
first index $n(x)$ for which $b_{n(x)}(x)\ge B_j^-$ and
$T^{n(x)}x\in\Sigma_{j+1}$. Each test is measurable.
On $\{n=p\}$, $b_{j,i}=b_p$ and $\beta_{j,i}=T^p$.
If $\mu_{j+1}(E)=0$, Lemma~\ref{lem:section} gives zero invariant
transverse measure to $E$. By invariance it also gives zero measure to
$\bigcup_{p\ge1}T^{-p}E$, which contains $\beta_{j,i}^{-1}E$ on its
domain. The restriction to $\Sigma_j$ is equivalent to $\mu_j$.
\end{proof}

\subsection{An infinite branch with prescribed band choices}

\begin{lemma}\label{lem:continuation}
There are increasing finite shear bounds $B_j^+\ge B_j^-$ and a set of
initial ordered pairs $\Omega_{\mathrm{slow}}\subset\Sigma_1$ of positive $\mu_1$-measure
with the following property. At each step in $\Sigma_j$ request a stay
or an advance using the path so far.
From any $(S_1,S_2)\in\Omega_{\mathrm{slow}}$ with either slit retained, an
infinite branch follows these requests, retaining the newest slit
and using only shears $B_j^-\le |b|\le B_j^+$.
\end{lemma}
\begin{proof}
Work on the common conull domain obtained by removing exceptional
sets and their preimages under all finite compositions of returns,
inverse returns and the maps $\beta_{j,i}$. These preimages are null by
Lemmas~\ref{lem:section}, \ref{lem:returns} and~\ref{lem:bridges}.

Set $\mathcal H_1=\{\mathrm{id}_{\Sigma_1}\}$ and, for $j\ge2$, let
\[
 \mathcal H_j=
 \bigl\{\beta_{j-1,i_{j-1}}\circ\cdots\circ\beta_{1,i_1}
       \mid (i_1,\ldots,i_{j-1})\in\{1,2\}^{j-1}\bigr\}.
\]
Each $H\in\mathcal H_j$ maps $\Sigma_1$ to $\Sigma_j$ on the common
conull domain. By Lemma~\ref{lem:bridges},
$\nu_j=\sum_{H\in\mathcal H_j}H_*\mu_1$ is finite and
$\nu_j\ll\mu_j$. Choose $\rho_j>0$ such that $\mu_j(E)<\rho_j$
implies $\nu_j(E)<2^{-j-1}$. Choose the $B_j^+\ge B_j^-$ successively
increasing so that Lemma~\ref{lem:signed-packing} holds with
$\eta=\rho_j/3$ and
\[
 \mu_j(\mathcal O_j)<\rho_j/3,\ \text{where}\ 
 \mathcal O_j=\{x:\max_{i=1,2} b_{j,i}(x)>B_j^+\}.
\]
The second condition follows from almost-everywhere finiteness of both passage times.

Let $N_{j,i}(x)$ be the set of points joined to $x$ with upper bound $B_j^+$.
Put $K_{j,0}=\Sigma_j$ on the common domain. A pair belongs to $K_{j,h+1}$
when both requests have successors at depth $h$. Explicitly, for each retained
index $i$ we require
\[
 N_{j,i}(x)\cap K_{j,h}\ne\varnothing,\qquad
 b_{j,i}(x)\le B_j^+,\qquad \beta_{j,i}(x)\in K_{j+1,h}.
\]
Induction gives $K_{j,h+1}\subset K_{j,h}$. The sets are measurable since
the first condition ranges over countably many positive and negative
return iterates with their elapsed times.

Let $h_j(x)$ be the least $h$ for which $x\notin K_{j,h}$, with
$h_j(x)=\infty$ if all tests succeed. Let $E_{j,i}$ consist of the
points of finite $h_j(x)$ with $N_{j,i}(x)\cap K_{j,h_j(x)-1}=\varnothing$.
This is a measurable set, by taking a union over the finite values of $h_j(x)$.
No two distinct points of $E_{j,i}$ are joined for index $i$.
Indeed, if $x,y$ were joined with $h_j(x)\le h_j(y)$, then
$y\in N_{j,i}(x)\cap K_{j,h_j(x)-1}$. By Lemma~\ref{lem:signed-packing},
\[
 F_j=\mathcal O_j\cup E_{j,1}\cup E_{j,2}
 \qquad\text{satisfies}\qquad \mu_j(F_j)<\rho_j.
\]
At a point of finite $h_j(x)$ outside $F_j$, both stays pass the test
at depth $h_j(x)-1$ and both passage times satisfy the bound.
Thus for some $i$ the passage satisfies
$h_{j+1}(\beta_{j,i}(x))\le h_j(x)-1$.
A positive integer cannot decrease indefinitely, so this process reaches
a point of $F_j$ at some level $j$, including $j=1$ if the root lies in $F_1$.
Only passages occur in this descent. Hence
\[
 \mu_1\{h_1<\infty\}
 \le\sum_{j\ge1}\sum_{H\in\mathcal H_j}\mu_1(H^{-1}F_j)
 =\sum_{j\ge1}\nu_j(F_j)\le\tfrac12 .
\]

Set $K_{j,\infty}=\bigcap_h K_{j,h}$ and
$\Omega_{\mathrm{slow}}=K_{1,\infty}$. For $x\in K_{j,\infty}$,
an advance retaining $S_i$ reaches $\beta_{j,i}(x)\in K_{j+1,\infty}$
within the bound. For a stay, the nested sets
$N_{j,i}(x)\cap K_{j,h}$ are nonempty. By the time separation in
Lemma~\ref{lem:section}, $N_{j,i}(x)$ is finite, so their intersection
contains a successor in $K_{j,\infty}$. Both conclusions hold for each
$i$. We may therefore retain the newly chosen slit and repeat for
the next request, however it depends on the path already chosen.
\end{proof}

\subsection{Prescribed peak bounds for the slit profile}

\begin{proposition}\label{prop:prescribed-slits}
There is a conull set of $X\in\mathcal H_1(1,1)$ such
that for every nondecreasing $r\colon[0,\infty)\to[0,\infty)$ tending
to infinity, $X$ has a sequence of splitting slits satisfying the
hypotheses of Proposition~\ref{prop:slit-profile} and
\[
 m_n=\log(1/d_n)\longrightarrow\infty,\qquad
 M_n=\log\frac{W_{n+1}}{W_n d_{n+1}}\le r(\log W_n)
 \quad\text{for all sufficiently large }n.
\]
\end{proposition}

\begin{proof}
Retain $S_1$ and represent each point of $\Sigma_1$ by the normalized
surface $Y$ with its ordered pair of splittings, so that the retained
slit is $e_1$ and the other slit is vertical. Write $g_w=[w,Jw/|w|^2]$ for $w$ near $e_1$. In a marked
period chart, the map
\[
 (w,b,Y)\longmapsto g_w u_bY
\]
restores the slit vector $w$ and the shear parameter $b$. Its local
volume element is $\mathrm d^2w\,db\,d\sigma(Y)$ by
Lemma~\ref{lem:section}. Cover the section by countably many such local
charts, taking each box small enough that forgetting the labels is
locally a period-coordinate isomorphism, up to a finite orbifold
quotient. Since $\mu_1(\Omega_{\mathrm{slow}})>0$, one chart contains
a compact $K_*\subset\Omega_{\mathrm{slow}}$ of positive transverse
measure. Let $K\subset\mathcal H_1(1,1)$ be the compact set of its
normalized surfaces with the labels forgotten.

The image of a sufficiently small open box in $(w,b)$ over $K_*$
has positive Masur--Veech measure by the volume formula and lies in
$\mathcal G=\mathrm{SL}_2(\mathbb R)K$. A compact exhaustion of the
group makes $\mathcal G$ a countable union of compact sets. It is
invariant, so Theorem~\ref{thm:mv-external} gives it full measure.
The set $\mathcal G$ is independent of $r$.

Fix $X=gY\in\mathcal G$ with $Y\in K$ and take a lift of $Y$ in $K_*$.
Transport its pair of splittings by $g$. Lemma~\ref{lem:continuation}
allows either slit to be retained initially. Call the longer slit $w_1$
and the other $w_0$, retaining $w_1$ and breaking a tie arbitrarily.
These subscripts record the order along the branch. Measure all lengths
in the coordinates of $X$.

Write $(w^-,w,w^+)=(w_{n-1},w_n,w_{n+1})$,
$\delta_-=w\times w^-$ and $\delta_+=w\times w^+$. Undoing the
shear $u_b$ and then the normalization gives
\begin{equation}\label{eq:ray-recurrence}
 w^+=[w,w^-/\delta_-]u_{-b}(0,\delta_+)
     =-b\delta_+ w+(\delta_+/\delta_-)w^- .
\end{equation}
From band $j$, both a stay and an advance satisfy
$d_n>\Delta_j$ and $\Delta_{j+1}<d_{n+1}<2\Delta_j$. Hence
$d_{n+1}/d_n<2$ and $|b|d_{n+1}>20$ by the lower shear cutoff.
Whenever $W_{n-1}\le W_n$, the triangle inequalities give
\[
 \left|\frac{W_{n+1}}{W_n}-|b|d_{n+1}\right|
 \le \frac{d_{n+1}}{d_n}\frac{W_{n-1}}{W_n}<2 .
\]
Since $W_0\le W_1$, induction yields $W_{n+1}\ge18W_n$. Dividing the error estimate by $d_{n+1}$ gives
\[
 \tfrac9{10}|b|\le\frac{W_{n+1}}{W_nd_{n+1}}\le\tfrac{11}{10}|b|.
\]
In particular $M_n\le\log(2B_j^+)$.

Given $r$, request an advance from level $j$ exactly when
\[
 r(\max\{0,\log W_n\})\ge\log(2B_{j+1}^+).
\]
Otherwise request a stay. Lemma~\ref{lem:continuation} supplies an
infinite branch for this rule. Lengths grow at least geometrically.
If the branch stayed forever at a fixed $j$, then $r(\max\{0,\log W_n\})$
would eventually exceed its finite threshold. Thus $j_n\to\infty$
and $d_n<2\Delta_{j_n}\to0$. For $j_n=j\ge2$, let $k<n$ satisfy
$j_k=j-1$ and $j_{k+1}=j$. The bound on $M_n$ at level $j$ and the threshold at $k$ give
\[
 M_n\le\log(2B_j^+)\le r(\max\{0,\log W_k\})
                         \le r(\max\{0,\log W_n\}).
\]
Choose $N$ with $W_N\ge1$ and $j_N\ge2$. Starting the sequence with
the old $w_{N-1},w_N$ gives $W_0\le W_1$, $W_1\ge1$, and preserves all
successive determinant and length bounds of Proposition~\ref{prop:slit-profile}.
\end{proof}

\begin{proof}[Proof of Theorem~\ref{thm:slow}]
Fix $X$ in the conull set of Proposition~\ref{prop:prescribed-slits}.
For the given $R$ put $r(s)=\inf_{u\ge s}R(u)$. Then $0\le r\le R$,
$r$ is nondecreasing, and $r(s)\to\infty$. Use the slit sequence supplied
by the proposition for $r$. Since $m_n\to\infty$,
Proposition~\ref{prop:slit-profile} gives a direction $\theta$ with
$d_{X,\theta}(s)\to\infty$.

For sufficiently large $s$, choose $n$ with $t_n\le2s\le t_{n+1}$.
As $d_n<1$, we have $s\ge t_n/2=\log W_n+m_n/2\ge\log W_n$.
Throughout this interval \eqref{eq:slit-roof} and the bound on $M_n$ give
\[
 d_{X,\theta}(s)\le C_X+\tfrac12 M_n
 \le C_X+\tfrac12 r(\log W_n)\le C_X+\tfrac12 r(s).
\]
Once $r(s)\ge2C_X$, the right-hand side is at most $r(s)\le R(s)$.
\end{proof}

\end{document}